\pdfoutput=1
\documentclass[11pt,a4paper]{article}
\usepackage[T1]{fontenc}
\usepackage[utf8]{inputenc}
\usepackage{lmodern}
\usepackage{amsmath,amssymb,amsthm}
\usepackage{graphicx}
\usepackage{booktabs}
\usepackage{array}
\usepackage{microtype}
\usepackage[margin=2.6cm]{geometry}
\usepackage{xcolor}
\usepackage{listings}
\usepackage[colorlinks=true,linkcolor=black,citecolor=black,urlcolor=blue!50!black]{hyperref}
\hypersetup{pdftitle={The Mosseri-Sadoc tiles in the golden module: every inflation rule, an inflation matrix
  without a tiling, and dodecahedra that fill tau\textasciicircum-2 of space},
  pdfauthor={Miguel E. Perez Ibarra, Jaziel Flores Rodriguez}}
\usepackage{caption}
\usepackage{placeins}

\newtheorem{theorem}{Theorem}
\newtheorem{proposition}[theorem]{Proposition}
\newtheorem{corollary}[theorem]{Corollary}
\newtheorem{lemma}[theorem]{Lemma}
\theoremstyle{definition}
\newtheorem{definition}[theorem]{Definition}
\newtheorem{result}[theorem]{Computational result}
\theoremstyle{remark}
\newtheorem{remark}[theorem]{Remark}

\newcommand{\R}{\mathbb{R}}
\newcommand{\Z}{\mathbb{Z}}
\newcommand{\Q}{\mathbb{Q}}
\newcommand{\Zt}{\mathbb{Z}[\tau]}
\newcommand{\M}{\mathcal{M}}
\newcommand{\vol}{\operatorname{vol}}
\newcommand{\GL}{\operatorname{GL}}
\newcommand{\Sym}{\operatorname{Sym}}
\newcommand{\Tb}[1]{\bar T_{#1}}
\newcommand{\Tf}{T_3^{\flat}}
\newcommand{\dd}[1]{d(#1)}
\newcommand{\tiletable}{%
\begin{tabular}{@{}llc>{\raggedright\arraybackslash}p{3.95cm}ccc@{}}\toprule
tile & union of & $(N_0,N_1,N_2)$ & faces & $12\vol$ & $\delta$ & $|\mathrm{Sym}|$\\\midrule
$T_1$ ($h$) & $(t_4{+}t_1{+}t_4)\cup(t_3{+}t_6{+}t_3)$ & $(8, 14, 8)$ & $4{\times}(1,1,\tau)$, $4{\times}(1,1,1,\tau)$ & $6\tau+4$ & $-10$ & $8$\\
$T_2$ ($a$) & $t_2{+}t_4$ & $(4, 6, 4)$ & $2{\times}(1,\tau,\tau)$, $2{\times}(\tau,\tau,\tau^2)$ & $2\tau+1$ & $5\tau$ & $4$\\
$T_3$ ($s$) & $t_5{+}t_6{+}t_5$ & $(6, 10, 6)$ & $5{\times}(1,\tau,\tau)$, $(1,1,1,1,1)$ & $4\tau+3$ & $5-5\tau$ & $10$\\
$T_4$ ($z$) & $t_5{+}t_6{+}t_3$ & $(6, 11, 7)$ & $3{\times}(1,1,\tau)$, $3{\times}(1,\tau,\tau)$, $(1,1,1,\tau)$ & $4\tau+2$ & $-5\tau$ & $2$\\
\addlinespace
$C$ ($r$) & $t_3{+}t_6{+}t_3$ & $(6, 12, 8)$ & $6{\times}(1,1,\tau)$, $2{\times}(1,\tau,\tau)$ & $4\tau+1$ & $-5-5\tau$ & $4$\\
\addlinespace
$T_1'$ & $T_1\cup T_4$ & $(8, 15, 9)$ & $4{\times}(1,1,\tau)$, $2{\times}(\tau,\tau,\tau^2)$, $(\tau,\tau^2,\tau^2)$, $(1,1,1,\tau)$, $(1,1,1,1,1)$ & $10\tau+6$ & $-10-5\tau$ & $2$\\
$T_3^{\flat}$ & $t_5{+}t_6{+}t_5$ & $(6, 10, 6)$ & $4{\times}(1,\tau,\tau)$, $2{\times}(1,1,1,\tau)$ & $4\tau+3$ & $5-5\tau$ & $2$\\
\addlinespace
$\bar T_1$ & $T_1\cup T_2\cup T_4$ & $(9, 15, 8)$ & $2{\times}(1,1,\tau)$, $(\tau,\tau,\tau^2)$, $3{\times}(1,1,1,\tau)$, $(\tau,\tau,\tau,\tau^2)$, $(1,1,1,1,1)$ & $12\tau+7$ & $-10$ & $2$\\
$\bar T_4$ & $T_2\cup T_4$ & $(5, 9, 6)$ & $3{\times}(1,1,\tau)$, $3{\times}(\tau,\tau^2,\tau^2)$ & $6\tau+3$ & $0$ & $6$\\
\bottomrule\end{tabular}}
\newcommand{\vertextable}{%
\begin{tabular}{@{}lp{0.86\linewidth}@{}}\toprule
tile & vertices (doubled coordinates)\\\midrule
$T_1$ & \raggedright $(-1,\,0,\,-1-\tau)$, $(0,\,1-\tau,\,-1)$, $(0,\,\tau+1,\,-1)$, $(\tau-1,\,1,\,0)$, $(1,\,0,\,-1-\tau)$, $(\tau,\,-\tau,\,-\tau)$, $(\tau,\,\tau,\,-\tau)$, $(\tau+1,\,1,\,0)$ \tabularnewline
$T_2$ & \raggedright $(0,\,\tau+1,\,-1)$, $(\tau,\,-\tau,\,\tau)$, $(\tau,\,\tau,\,\tau)$, $(\tau+1,\,1,\,0)$ \tabularnewline
$T_3$ & \raggedright $(-\tau,\,0,\,-1)$, $(-\tau,\,0,\,1)$, $(0,\,-1,\,-\tau)$, $(0,\,-1,\,\tau)$, $(1,\,-\tau,\,0)$, $(1,\,\tau,\,0)$ \tabularnewline
$T_4$ & \raggedright $(0,\,1-\tau,\,-1)$, $(\tau-1,\,1,\,0)$, $(\tau,\,-\tau,\,-\tau)$, $(\tau,\,-\tau,\,\tau)$, $(\tau+1,\,-1,\,0)$, $(\tau+1,\,1,\,0)$ \tabularnewline
$C$ & \raggedright $(-1,\,0,\,-1-\tau)$, $(0,\,1-\tau,\,-1)$, $(\tau-1,\,1,\,0)$, $(1,\,0,\,-1-\tau)$, $(\tau,\,-\tau,\,-\tau)$, $(\tau,\,\tau,\,-\tau)$ \tabularnewline
$T_1'$ & \raggedright $(-1,\,0,\,-1-\tau)$, $(0,\,\tau+1,\,-1)$, $(1,\,0,\,-1-\tau)$, $(\tau,\,-\tau,\,-\tau)$, $(\tau,\,-\tau,\,\tau)$, $(\tau,\,\tau,\,-\tau)$, $(\tau+1,\,-1,\,0)$, $(\tau+1,\,1,\,0)$ \tabularnewline
$T_3^{\flat}$ & \raggedright $(-\tau,\,0,\,1)$, $(0,\,-1,\,-\tau)$, $(0,\,-1,\,\tau)$, $(0,\,1,\,-\tau)$, $(1,\,-\tau,\,0)$, $(1,\,\tau,\,0)$ \tabularnewline
$\bar T_1$ & \raggedright $(-1,\,0,\,-1-\tau)$, $(0,\,\tau+1,\,-1)$, $(1,\,0,\,-1-\tau)$, $(\tau,\,-\tau,\,-\tau)$, $(\tau,\,-\tau,\,\tau)$, $(\tau,\,\tau,\,-\tau)$, $(\tau,\,\tau,\,\tau)$, $(\tau+1,\,-1,\,0)$, $(\tau+1,\,1,\,0)$ \tabularnewline
$\bar T_4$ & \raggedright $(-1-\tau,\,1,\,0)$, $(-\tau,\,\tau,\,-\tau)$, $(-1,\,0,\,-1-\tau)$, $(0,\,\tau+1,\,-1)$, $(\tau,\,-\tau,\,\tau)$ \tabularnewline
\bottomrule\end{tabular}}

\graphicspath{{./}{../}}
\newcommand{\fig}[2][\linewidth]{\includegraphics[width=#1]{#2}}
\title{The Mosseri--Sadoc tiles in the golden module\\[4pt]\large
  every inflation rule, an inflation matrix without a tiling,\\ and dodecahedra that fill $\tau^{-2}$ of space}
\author{Miguel E.~P\'erez Ibarra\thanks{Formerly Escuela Superior de F\'isica y
    Matem\'aticas, Instituto Polit\'ecnico Nacional, Mexico City, Mexico.
    E-mail: \texttt{supersluky@gmail.com}.}
  \and Jaziel Flores Rodr\'iguez\thanks{Formerly Escuela Superior de F\'isica y
    Matem\'aticas, Instituto Polit\'ecnico Nacional, Mexico City, Mexico.
    E-mail: \texttt{jf@saptiva.com}.}}
\date{December 2026}

\begin{document}
\maketitle

\begin{abstract}
The four composite tiles of Mosseri and Sadoc tile space with icosahedral symmetry and inflate by the
golden ratio $\tau$.  Their inflation is known as a $4\times4$ matrix, fixed by volume and Dehn
invariant, and as a decorated rule in the projection class.  We determine all the dissections
behind the matrix.  The tiles have their vertices in the $\Zt$-module $\M$ spanned by the six
five-fold axes and all their faces normal to these axes; for such polytopes we give an exact and
complete search, based on three facts: the smallest uncovered point of a partial tiling is a vertex;
a tangent cone is a union of $32$ chambers; two tiles are separated by one of the $31$ symmetry
axes.  The inflated tiles have exactly $28$, $2$, $10$ and $4$ dissections ($6$, $1$, $2$, $2$ up to
symmetry) and the regular dodecahedron has $1680$ ($15$ up to symmetry); none is invariant under
the symmetry group of its tile.  Volume and Dehn invariant force the composition of any dissection
but do not guarantee one: for the modified tiles of Al~Raisi, Koca, Koca and Koc the inflation
matrix $N$ is not realised, because the inflated tile $\tau\Tb1$ and the dodecahedron of edge $\tau$
admit no dissection, while $N^2$ is.  One of the modified tiles is a cell of the star cut of the
dodecahedron, the spike of Goodman-Strauss's Dodecafoam, and all seven cells of the star cut are
unions of composite tiles.  A substitution also needs marked tiles.  Among all rules and markings
exactly one, up to symmetry, keeps the Galois conjugates of the vertices of its supertiles inside the
triacontahedral window of the projection class, so it is the decorated inflation of Papadopolos and
Ogievetsky.  It puts a unit dodecahedron in every second-order supertile that can contain one; these
dodecahedra are disjoint and occupy exactly the fraction $\tau^{-2}$ of space.
\end{abstract}


\section{Introduction}\label{sec:intro}

\paragraph{The tiles.}  Kramer \cite{Kramer82} filled space with icosahedral symmetry using seven
elementary cells, and Mosseri and Sadoc \cite{MS82} reduced them to four tiles, which inflate by the
golden ratio $\tau=(1+\sqrt5)/2$.  The four tiles are unions of six \emph{golden tetrahedra}, with
edges of length $1$ and $\tau$ along two-fold axes; Kramer and Papadopolos \cite{KP94} obtained the
tetrahedra from the root lattice $D_6$ by cut and project, and Papadopolos, Hohneker and Kramer
\cite{PHK00} gave the inflation rules of the resulting decorated tetrahedra.  Papadopolos and
Ogievetsky \cite{PO00,OP01} showed that the six tetrahedra admit no stone inflation, that the
Dehn invariants of the four Mosseri--Sadoc tiles form an eigenvector of the inflation matrix for the
eigenvalue $\tau$ (the volumes belong to $\tau^3$), that the two eigenvectors determine the matrix,
and they gave inflation rules for decorated tiles in the projection class, noting that the rules of
Sadoc and Mosseri, without decoration, do not define the inflation--deflation procedure uniquely.  Koca, Koc, Koca
and Al-Siyabi \cite{KKKA21} rederived the tiles from the Delone cells of $D_6$, dissected the regular
dodecahedron into them, and pointed out that dodecahedra of edge $1$ and $\tau$ appear in the
inflated tiles.  Al~Raisi, Koca, Koca and Koc \cite{AKKK26} recently regrouped the tiles into four
\emph{modified} tiles, with a new inflation matrix $N$ and a dissection of the dodecahedron with
three-fold symmetry.

In all these works the inflation of the four tiles is a matrix, plus one geometric rule (decorated,
in \cite{PO00}) or one or two explicit dissections (in \cite{KKKA21,AKKK26}).  We ask:
\begin{quote}\itshape
in how many ways is $\tau T$ a union of tiles, for each tile $T$?  Is a non-negative integer matrix
compatible with volume and Dehn invariant always the matrix of a tiling?  Which of the dissections
are those of the projection class?
\end{quote}

\paragraph{The setting.}  In the coordinates of \cite{KKKA21}, doubled, every vertex of every tile
lies in the $\Zt$-module
\[ \M=\Zt\,(1,\tau,0)+\Zt\,(0,1,\tau)+\Zt\,(\tau,0,1), \]
the span of the six five-fold axes of the icosahedron, on which the icosahedral group acts by $120$
matrices of $\GL(3,\Zt)$, and every face of the four composite tiles is normal to a five-fold axis.
This is the setting of the star cut of the dodecahedron \cite{SDR}: the twelve face planes of a
dodecahedron cut the convex hull of its final stellation into $165$ cells of seven shapes (Kramer's
cells), with vertices in $\M$ and faces normal to five-fold axes.  In the same coordinates the unit
dodecahedron of \cite{KKKA21} is that hull.  All decisions below are taken in integer arithmetic on
the six integer coordinates of points of $\M$.

\paragraph{Results.}  We write $T_1,\dots,T_4$ for the composite tiles ($h,a,s,z$ in the notation of
Mosseri and Sadoc; Table~\ref{tab:tiles}), $\dd{\lambda}$ for the regular dodecahedron of edge
$\lambda$, and call \emph{five-fold polytope} a convex polytope all of whose facets are normal to
five-fold axes.
\begin{enumerate}\itemsep2pt
\item \emph{A complete search} (Section~\ref{sec:search}).  For a five-fold polytope $P$ and a finite
  set of five-fold tiles in the $120$ icosahedral orientations, an algorithm lists every dissection
  of $P$ exactly once (Theorem~\ref{thm:search}).  It rests on a corner lemma valid for all convex
  tiles (Lemma~\ref{lem:corner}).
\item \emph{The rule lists} (Section~\ref{sec:lists}).  $\tau T_1$, $\tau T_2$, $\tau T_3$, $\tau T_4$
  have $28$, $2$, $10$, $4$ dissections, in $6$, $1$, $2$, $2$ classes under the symmetry groups of
  the tiles (of orders $8$, $4$, $10$, $2$), and $\dd1$ has $1680$ dissections in $15$ classes
  (Theorem~\ref{thm:lists}).  No dissection is invariant under the symmetry group of its tile, so a
  substitution needs marked tiles, as in \cite{PO00}.  The two dissections printed in
  \cite{KKKA21} are located in the list; one of them has misprints (Remark~\ref{rem:appendix}).
\item \emph{Invariants are necessary, not sufficient} (Section~\ref{sec:invariants}).  Volume and Dehn
  invariant fix the composition of every five-fold polytope that is a union of the four tiles
  (Proposition~\ref{prop:forced}, the argument of \cite{PO00,AKKK26} for arbitrary targets).  This
  excludes some scales, but $\sqrt5\,T_1$, $2T_1$, $2T_2$, $2T_4$ have a non-negative
  integer composition and no dissection (Result~\ref{res:scales}).
\item \emph{Two remarks of \cite{KKKA21}} (Section~\ref{sec:variants}).  The other convex union
  $t_5+t_6+t_5$ has the volume and the Dehn invariant of $T_3$; it cannot replace $T_3$, but it can
  be a fifth tile.  The system with $T_1\cup T_4$ in place of $T_1$ is closed under inflation.
\item \emph{The modified tiles} (Section~\ref{sec:mms}).  The matrix $N$ of \cite{AKKK26} is not the
  matrix of a tiling: $\tau\Tb1$ has no dissection into modified tiles, nor has $\dd\tau$; all four
  $\tau^2\Tb{i}$ have, so the modified tiles inflate by $\tau^2$ with matrix $N^2$
  (Theorem~\ref{thm:mms}).
\item \emph{The star cut} (Section~\ref{sec:starcut}).  $\Tb4$ is the spike of the star cut, $T_3$ the
  hat, $T_2$ the wedge, and each of the seven cells, scaled by $\tau^3$, is a union of composite tiles
  (Theorem~\ref{thm:cells}).  Hence the star cut of $\dd{\tau^3}$ is a tiling by $913$ composite tiles,
  every finite stage of Goodman-Strauss's Dodecafoam \cite{GS99} refines to a tiling by composite
  tiles of one size, and the three stellations of the dodecahedron are tiled by them.
\item \emph{The dodecahedral structure} (Section~\ref{sec:structure}).  A substitution is a choice of
  dissections and of a marking of the tiles.  Of the $24$ classes of rule choices exactly two admit
  markings that give a dodecahedron $\dd1$ in each of $\tau^2T_1$, $\tau^2T_3$, $\tau^2T_4$
  (Result~\ref{res:two}); both are nested in the sense of \cite{PO00}.  These dodecahedra are pairwise
  disjoint and fill exactly the fraction $\tau^{-2}=2-\tau$ of space (Theorem~\ref{thm:density}).  More
  than $10^{12}$ markings have this property.
\item \emph{The rule of the projection class} (Section~\ref{sec:window}).  The vertices of every
  hierarchical tiling lie in a coset of the submodule $F\subset\M$ of index $4$ generated by the
  two-fold vectors, the projection of $D_6$, and in a tiling of the projection class their Galois
  conjugates lie in a triacontahedron.  Exactly one marked substitution, up to the symmetries of the
  tiles, satisfies this condition on its supertiles of levels $\le6$ (Result~\ref{res:selection}); it
  is therefore the inflation of the decorated tiles of \cite{PO00} (Theorem~\ref{thm:po}).  It has one
  of the two dodecahedral shapes and its marking produces the dodecahedra, dissected as in the
  three-fold construction of \cite{KKKA21}.  In a supertile of level $6$ its vertices are all the
  points of their coset with conjugate in the window, and the centres of its dodecahedra all the points
  of another coset with conjugate in the window scaled by $\tau^{-2}$ (Result~\ref{res:model}).
\end{enumerate}
Section~\ref{sec:discussion} lists what is open; the largest open point is the four-dimensional
analogue, which \cite{AKKK26} single out.

\paragraph{What is and is not new.}  The tiles, their volumes, the inflation matrix, its spectrum and
its relation to the Dehn invariant, the decorated inflation in the projection class and the
triacontahedral window of that class are in \cite{MS82,KP94,PO00,OP01}; the dissection of the
dodecahedron, the matrix for $T_1\cup T_4$ and the dodecahedral counts along one hierarchy are in
\cite{KKKA21}; the modified tiles and their matrix are in \cite{AKKK26}.  New here are the search,
the complete lists, the non-realisability of $N$, the examples showing that the invariants are not
sufficient, the identification with the cells of the star cut, the selection of the rules by the
dodecahedra, the place of the inflation of \cite{PO00} in the lists, and the density $\tau^{-2}$ with
its window.  Statements called \emph{Computational
result} are outputs of exact, exhaustive computations; the programs are distributed with the article.

\section{The module, the tiles, the two invariants}\label{sec:setting}

\paragraph{The module.}  Let $\tau=(1+\sqrt5)/2$, $\sigma=1-\tau=-\tau^{-1}$.  The twelve vectors
$(\pm1,\pm\tau,0)$ and their cyclic permutations are the five-fold directions; adjacent ones have
inner product $\tau$, and $|e|^2=\tau+2$.  The module $\M$ is free of rank $3$ over $\Zt$ with basis
$g_1=(1,\tau,0)$, $g_2=(0,1,\tau)$, $g_3=(\tau,0,1)$; it has index $4$ in $\Zt^3$.  A point of $\M$ is
written with six integers, $x=\sum_j(a_j+b_j\tau)g_j$.  The icosahedral group $G$ of order $120$
permutes the twelve directions and acts on $\M$ by matrices of $\GL(3,\Zt)$, that is, by $6\times6$
integer matrices on the six coordinates.  For $w\in\M$ the map $x\mapsto w\cdot x$ is a pair of integer
linear forms in the six coordinates (rational and $\tau$ part), and the sign of $A+B\tau$, $A,B\in\Z$,
is decided by integer arithmetic.  The Galois conjugation $\tau\mapsto\sigma$, applied to the three
coordinates of $x\in\M\subset\Zt^3$, is the \emph{star map} $x\mapsto x^\ast$.  The directions of the $15$ two-fold axes are the sums of two adjacent five-fold
directions and those of the $10$ three-fold axes the sums of three mutually adjacent ones; all lie
in $\M$.

\paragraph{Coordinates.}  We use the coordinates of \cite{KKKA21} multiplied by $2$: their vectors
$l_i=\tfrac12(1,\tau,0),\dots$ become the five-fold directions $e_i$, the vertices of their unit
dodecahedron $\dd1$ become the $20$ points $(0,\pm\tau^2,\pm1)$ and cyclic, $(\pm\tau,\pm\tau,\pm\tau)$,
and $\dd1$ becomes $\{x: e\cdot x\le\tau^3\text{ for the twelve }e\}$.  Lengths, volumes and Dehn
coefficients are nevertheless quoted in the units of \cite{KKKA21} (the edge of $\dd1$ is $1$).

\begin{definition}\label{def:fivefold}
A \emph{five-fold polytope} is a convex polytope with non-empty interior all of whose facets are normal
to five-fold axes.  Its \emph{support vector} is $(h_e)_e$, $h_e=\max_{x\in P}e\cdot x$, over the twelve
five-fold directions.
\end{definition}
The edges of a five-fold polytope are parallel to two-fold axes, and its dihedral angles are
$\alpha=\arctan2$ (between facets whose outer normals make the angle $\pi-\alpha$) or $\pi-\alpha$.

\paragraph{The tiles.}  The six golden tetrahedra $t_1,\dots,t_6$ have $1,2,3,3,4,5$ edges of length
$\tau$ and the others of length $1$; their faces are Robinson triangles $(1,1,\tau)$, $(1,\tau,\tau)$,
normal to five-fold axes, and equilateral triangles of edge $1$ or $\tau$, normal to three-fold axes
\cite{KKKA21}.  The composite tiles are obtained by gluing them along the equilateral faces
(Table~\ref{tab:tiles}, Figure~\ref{fig:tiles}; vertices in the Appendix).  We checked in $\M$, for
the $32$ tetrahedra listed in \cite{KKKA21}, the edge lengths, volumes and face types of their Table~1,
and for the composite tiles their Table~2: there is no discrepancy.  Each tile of
Table~\ref{tab:tiles} is a five-fold polytope, equal to the union of its tetrahedra.

\begin{table}[t]\centering\footnotesize
\tiletable
\caption{The tiles.  $T_1,\dots,T_4$: composite tiles of Mosseri and Sadoc, with their names in
\cite{MS82,PO00}; $C$ is the tile $r$ of \cite{PO00} and $T_1=E\cup C$, $E=t_4+t_1+t_4$ not convex;
$T_1'$ and $\Tf$: Section~\ref{sec:variants}; $\Tb1,\Tb4$: modified tiles of \cite{AKKK26}, which also
use $\Tb2=T_2$, $\Tb3=T_3$.  $(N_0,N_1,N_2)$: vertices, edges, faces; faces by edge lengths; $\delta$:
Dehn coefficient~(\ref{eq:dehn}); $|\Sym|$: order of the symmetry group.  Units of
\cite{KKKA21}.}\label{tab:tiles}
\end{table}

\begin{figure}[t]\centering
\fig{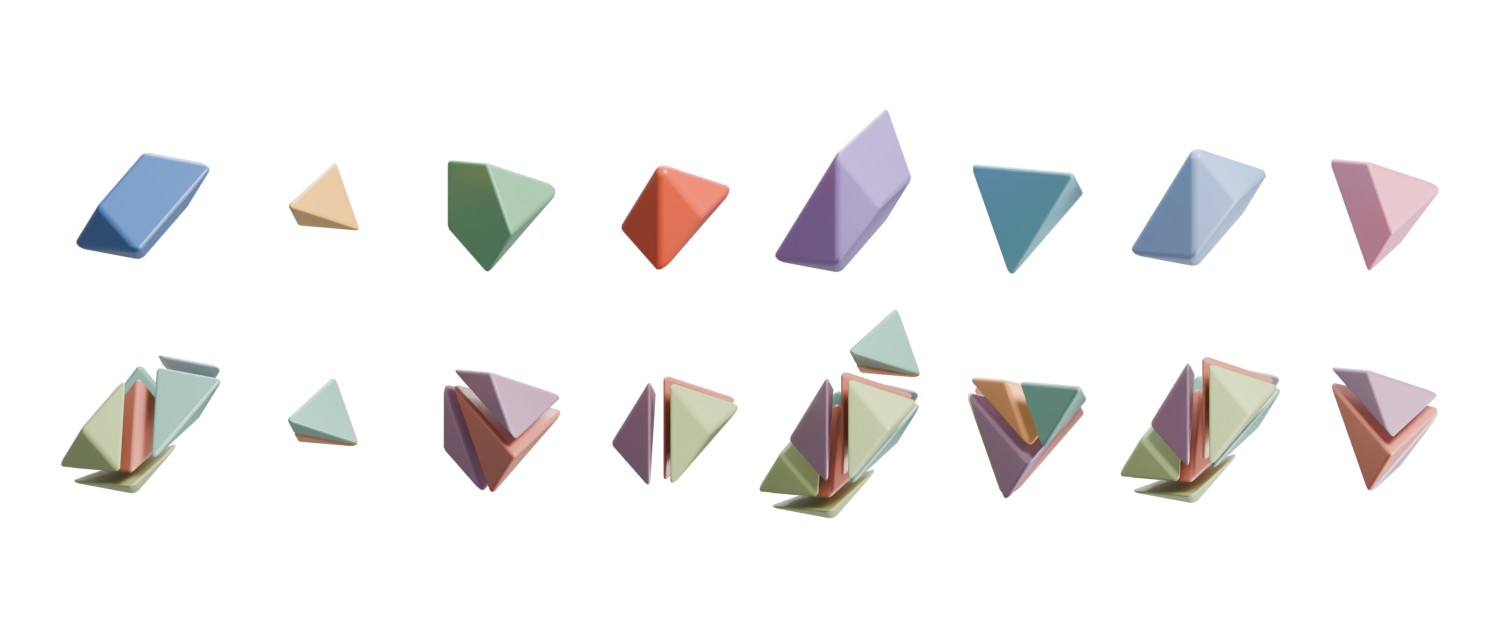}
\caption{Top row: $T_1$, $T_2$, $T_3$, $T_4$, $\Tb1$, $\Tb4$, $T_1'$, $\Tf$.  Bottom row: the same tiles
separated into golden tetrahedra, coloured by type $t_1,\dots,t_6$.}\label{fig:tiles}
\end{figure}

The symmetry groups are not in the cited articles.  $T_4$ has a mirror, so it is not chiral as a
solid; the remark of \cite{KKKA21} that $T_4$ is not mirror symmetric concerns its decomposition into
tetrahedra.

\paragraph{The two invariants.}  The Dehn invariant of a polytope is
$D(P)=\sum_{\text{edges}}\ell(e)\otimes\theta(e)\in\R\otimes_\Q\R/\pi\Q$, additive under dissection
\cite{Dehn01}.  For a five-fold polytope $\theta(e)\in\{\alpha,\pi-\alpha\}$ and $\alpha/\pi$ is
irrational \cite{CRS99}, so
\begin{equation}\label{eq:dehn}
D(P)=\delta(P)\otimes\alpha,\qquad \delta(P)=\sum_{\theta(e)=\alpha}\ell(e)-\sum_{\theta(e)=\pi-\alpha}\ell(e),
\end{equation}
and the \emph{Dehn coefficient} $\delta$ is additive, invariant under isometries, and
$\delta(\lambda P)=\lambda\,\delta(P)$.  For the tiles $\delta\in\Zt$ (Table~\ref{tab:tiles}); the values
for $T_1,\dots,T_4$ are those of \cite{PO00}, and those for $\Tb1,\Tb4$ those of \cite{AKKK26}.

\section{The search}\label{sec:search}

Let $P$ be a five-fold polytope and $\mathcal T$ a finite set of five-fold polytopes, the prototiles.
A \emph{tile} is $gT+t$ with $T\in\mathcal T$, $g\in G$, $t\in\R^3$; a \emph{dissection} of $P$ is a set
of tiles with pairwise disjoint interiors and union $P$.  Tiles are thus taken in the $120$ orientations
of the icosahedral group, as in all the tilings cited, and every statement below on the number or the
existence of dissections is meant in this sense.  We order $\R^3$ lexicographically.

\begin{lemma}[Corner lemma]\label{lem:corner}
Let $P$ be a convex polytope and $A_1,\dots,A_m\subset P$ convex polytopes with pairwise disjoint
interiors, not covering $P$.  Let $U$ be the closure of $P\setminus\bigcup A_j$ and $p$ its
lexicographically smallest point.  Then $p$ is a vertex of $P$ or of some $A_j$.  Moreover, if
$A_1,\dots,A_m$ is part of a dissection of $P$ into convex polytopes, every other tile of the
dissection that contains $p$ has $p$ as its smallest point, hence as a vertex.
\end{lemma}
\begin{proof}
The second statement is immediate: such a tile lies in $U$ and contains $p$.  For the first, suppose
that $p$ is a vertex of none of the bodies.  Near $p$ everything is a cone with apex $p$; translate
$p$ to the origin.  Each $A_j$ containing $p$ has there a tangent cone $K_j$ which is a closed
half-space ($p$ in the relative interior of a facet) or a wedge, the intersection of two closed
half-spaces through $0$ ($p$ in the relative interior of an edge); $p$ is not interior to $A_j$.  If
$p$ lies on the boundary of $P$, the closed complement of the tangent cone of $P$ is a half-space, or
the complement of a wedge, which is the union of a half-space and a wedge with disjoint interiors;
we add these to the list.  We obtain closed cones $K_1,\dots,K_n$ with disjoint interiors, each a
half-space or a wedge, and the tangent cone of $U$ at $p$ is $K_U=\overline{\R^3\setminus\bigcup K_j}$.
It has non-empty interior, because $p\in U$ and $U$ is the closure of an open set which is conical
near $p$, and it lies in the cone of lexicographically non-negative vectors, because $p$ is the
smallest point of $U$.  Hence there is a linear form $f$, namely $f=x_1+\varepsilon x_2+\varepsilon^2x_3$
with $\varepsilon>0$ small, such that $f>0$ on $K_U\setminus\{0\}$, $f$ does not vanish on the
edge direction of any wedge $K_j$, and no half-space $K_j$ is bounded by $\ker f$.

Let $\Pi_\pm=\{f=\pm1\}$.  Since $K_U\cap\Pi_-=\emptyset$, the sets $S_j=K_j\cap\Pi_-$ tile the plane
$\Pi_-$.  Each $S_j$ is a closed half-plane (if $K_j$ is a half-space) or a convex sector with apex
the point where the edge of the wedge $K_j$ meets $\Pi_-$.  Write $S_j$ as the intersection of two
closed half-planes $h_{j,1},h_{j,2}$ of $\Pi_-$, equal if $S_j$ is a half-plane.  Call \emph{end} of
$S_j$ each of the two unbounded directions of its boundary.  Far from the apexes, the points of an
end of $S_j$ lying on a line $L$ have on the other side of $L$ a single piece $S_k$, whose boundary
then contains that part of $L$; so the ends are matched in pairs, and the two half-planes attached
to a pair of matched ends are the two sides of one line.  Hence
\[ \sum_{j=1}^n\bigl(\mathbf 1_{h_{j,1}}+\mathbf 1_{h_{j,2}}\bigr)=n\quad\text{almost everywhere on }\Pi_-. \]
The cone $-K_j$ meets $\Pi_-$ in the closure of the complement of $h_{j,1}\cup h_{j,2}$, whose
indicator is $1-\mathbf 1_{h_{j,1}}-\mathbf 1_{h_{j,2}}+\mathbf 1_{S_j}$ almost everywhere.  Summing, and
using $\sum_j\mathbf 1_{S_j}=1$,
\[ \sum_{j=1}^n\mathbf 1_{(-K_j)\cap\Pi_-}=n-n+1=1\quad\text{almost everywhere on }\Pi_-. \]
So the cones $-K_j$ cover $\Pi_-$, that is, the cones $K_j$ cover $\Pi_+$.  They cover $\Pi_-$ as
well, hence all of $\R^3$, and $K_U$ has empty interior: a contradiction.
\end{proof}
For polyominoes the lemma is the rule ``fill the first empty cell'' of backtracking searches.  Here
the tiles are arbitrary convex polytopes and need not meet face to face.

\begin{lemma}[$32$ chambers]\label{lem:chambers}
The six planes through $0$ normal to the five-fold axes cut $\R^3$ into $32$ open chambers, $12$ around
the five-fold directions and $20$ around the three-fold directions.  The tangent cone of a five-fold
polytope with support vector $(h_e)$ at a point $s$ is the closure of the union of the chambers
$c$ such that $e\cdot c<0$ for every $e$ with $e\cdot s=h_e$.
\end{lemma}
\begin{proof}
The six great circles cut out by the planes are the edges of a spherical icosidodecahedron, whose
faces are $12$ pentagons, centred at the five-fold directions, and $20$ triangles, centred at the
three-fold directions.  The tangent cone at $s$ is
$\{d: e\cdot d\le0\text{ for all active }e\}$: the active facets give this cone, and an active
direction $e$ that is not a facet normal supports $P$ at $s$, so its inequality holds on the cone.
Each chamber lies on one side of each plane.
\end{proof}

\begin{lemma}[$31$ axes]\label{lem:axes}
Two five-fold polytopes have disjoint interiors if and only if, for one of the $31$ symmetry axes $a$
(six five-fold, ten three-fold, fifteen two-fold), $\max_Aa\cdot x\le\min_Ba\cdot x$ or
$\max_Ba\cdot x\le\min_Aa\cdot x$.
\end{lemma}
\begin{proof}
By the separating axis theorem \cite{GLM96}, two convex polytopes with disjoint interiors are separated
by a plane normal to a facet normal of one of them or to the cross product of an edge of one and an
edge of the other.  Facet normals are five-fold.  Two distinct five-fold planes meet along a two-fold
axis, so edges are two-fold; two two-fold axes make an angle of $36^\circ$, $72^\circ$, $60^\circ$ or
$90^\circ$, and are then both perpendicular to a five-fold, three-fold or two-fold axis.
\end{proof}

\paragraph{The algorithm.}  An \emph{oriented tile} is a set $gT$, $T\in\mathcal T$, translated so that
its smallest vertex is the origin; there are $|G|/|\Sym T|$ of them for each prototile.  For each we
store its vertices in $\M$, its support vector, its intervals on the $31$ axes and the chamber mask of
its tangent cone at the origin.  A state is a set of placed tiles and a table of \emph{event points}
(the vertices of $P$ and of the placed tiles), each with the mask of the chambers already covered
around it (those of the placed tiles, and those outside the tangent cone of $P$).

\begin{lstlisting}
procedure search(state):
    p := the smallest event point whose mask is not full
    if there is none: report the placed tiles; return
    c := the first chamber not covered at p
    for each oriented tile o whose cone at the origin contains c and
                                 misses the chambers covered at p:
        if o + p lies in P (support vector) and is separated from
                          every placed tile (31 axes):
            place o + p; update the masks; search(state); remove o + p
\end{lstlisting}

\begin{theorem}\label{thm:search}
Let $P$ and the prototiles be five-fold polytopes with vertices in $\M$.  The procedure terminates and
reports every dissection of $P$ exactly once.  Every tile of every dissection has its vertices in $\M$.
\end{theorem}
\begin{proof}
If no event point has an incomplete mask, the uncovered region is empty by Lemma~\ref{lem:corner}
(its smallest point would be an event point, with incomplete mask by Lemma~\ref{lem:chambers}).
Otherwise let $p$ be the smallest event point with incomplete mask; it is the smallest point of the
uncovered region.  In any dissection extending the state, the tiles through $p$ not yet placed have
$p$ as smallest vertex (Lemma~\ref{lem:corner}), their tangent cones at $p$ are unions of chambers
(Lemma~\ref{lem:chambers}) partitioning the uncovered chambers, and exactly one of them contains the
chamber $c$.  It is $o+p$ for exactly one oriented tile $o$, which the loop tries; it lies in $P$
and is separated from the placed tiles, and these two conditions are tested exactly
(Lemma~\ref{lem:axes}).  So every dissection is reached along exactly one branch.  A branch places a
tile of positive volume at each step, and the positions are in $\M$ by induction.
\end{proof}

The implementation (\texttt{mssolver.py}, and \texttt{mssearch.cpp} with $64$-bit integers and
$128$-bit products for the signs) uses floating point only as a filter with a guard band; every
equality or sign near the band is decided on the integers.  As checks, the Python and C++ versions
produce the same lists and the same numbers of nodes; each list is closed under the symmetry group of
its target, although the lexicographic order breaks that symmetry (this is asserted at run time); and
the negative results below were obtained again with the order $(-x_2,x_3,x_1)$, which gives different
search trees (\texttt{out/verify.txt}).

\section{The rule lists}\label{sec:lists}

\begin{theorem}\label{thm:lists}
The dissections of $\tau T_i$ and of $\dd1$ into composite tiles are as in Table~\ref{tab:lists}.
No dissection of $\tau T_i$ is invariant under $\Sym(T_i)$, and no dissection of $\dd1$ has a symmetry
of order $3$ or $5$.
\end{theorem}
\begin{proof}
The lists are the output of the search of Theorem~\ref{thm:search} (\texttt{out/rules\_MS.txt}); the
classes and the symmetries are computed on the lists.
\end{proof}

\begin{table}[t]\centering\small
\begin{tabular}{@{}lrrlr@{}}\toprule
target & dissections & classes & sizes of the classes & composition\\\midrule
$\tau T_1$ & $28$ & $6$ & $8,8,4,4,2,2$ & $T_1+2T_2+2T_3+2T_4$\\
$\tau T_2$ & $2$ & $1$ & $2$ & $2T_2+T_3$\\
$\tau T_3$ & $10$ & $2$ & $5,5$ & $T_1+2T_2+T_3+T_4$\\
$\tau T_4$ & $4$ & $2$ & $2,2$ & $T_1+T_2+T_3+T_4$\\
$\tau C$ & $2$ & $1$ & $2$ & $T_1+T_3+T_4$\\\addlinespace
$\dd1$ & $1680$ & $15$ & $13\times120$, $2\times60$ & $3T_1+4T_2+4T_4$\\\bottomrule
\end{tabular}
\caption{All dissections into the composite tiles $T_1,\dots,T_4$ (Theorem~\ref{thm:lists}).  Classes:
orbits under the symmetry group of the target.}\label{tab:lists}
\end{table}

\begin{figure}[t]\centering
\fig{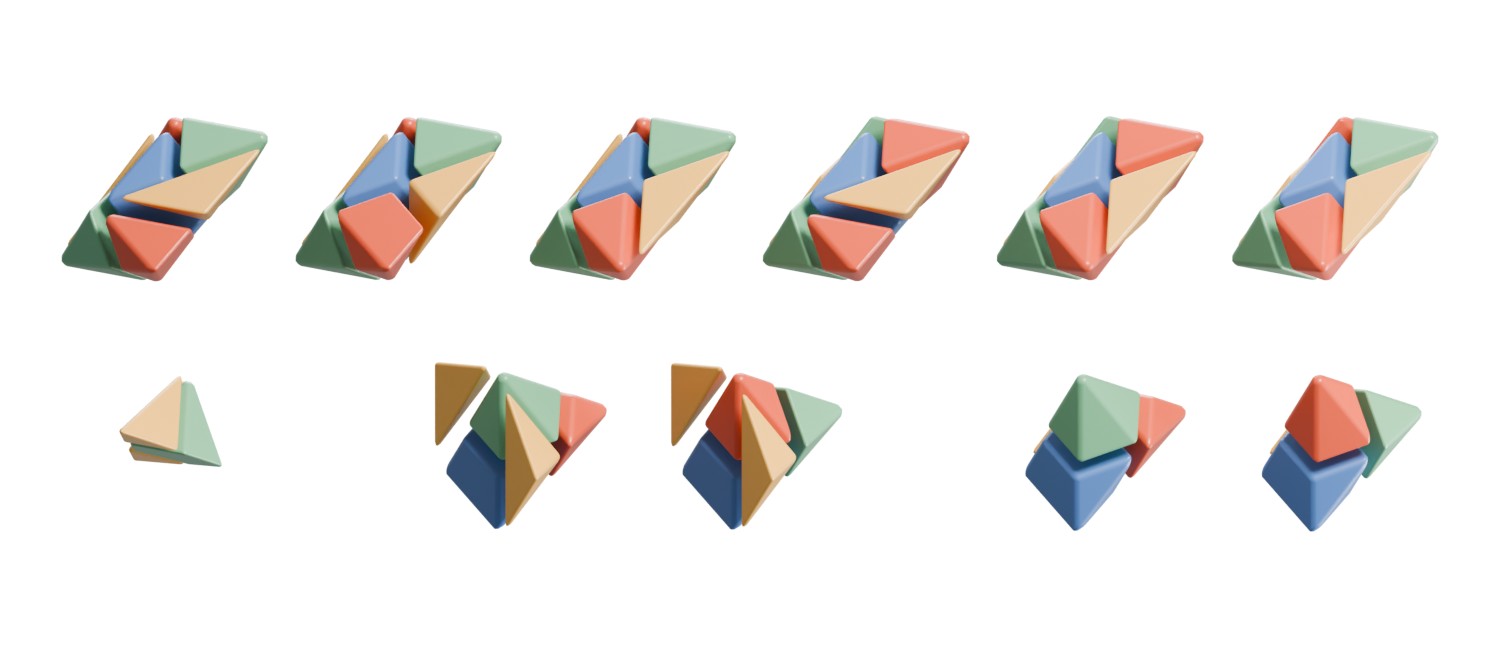}
\caption{One dissection from each class.  Top: the six classes of $\tau T_1$.  Bottom: $\tau T_2$; the
two classes of $\tau T_3$; the two classes of $\tau T_4$.  $T_1$ blue, $T_2$ amber, $T_3$ green, $T_4$
red; pieces moved apart.}\label{fig:rules}
\end{figure}

\begin{figure}[t]\centering
\fig[0.92\linewidth]{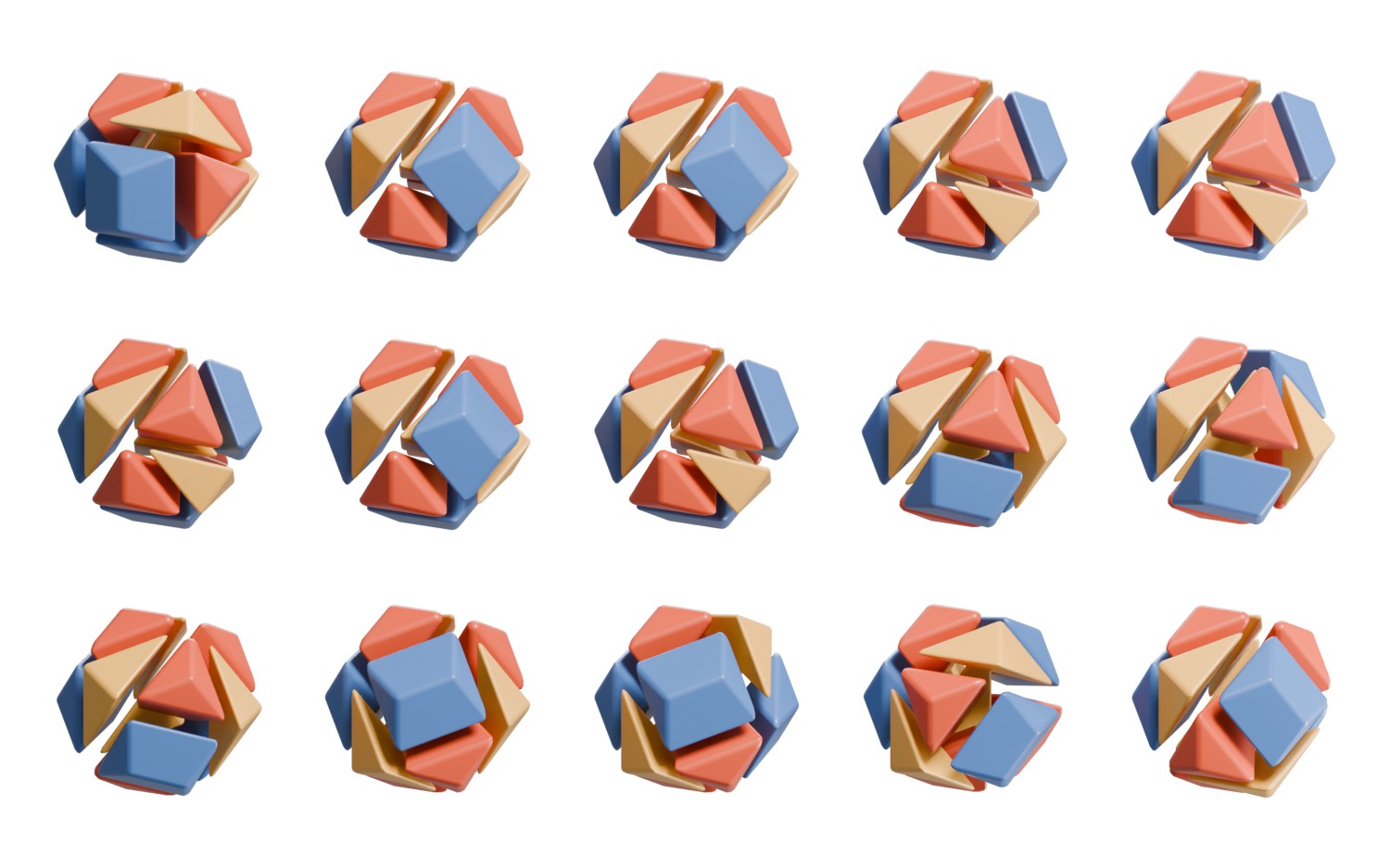}
\caption{The $15$ classes of dissections of the dodecahedron into $3T_1+4T_2+4T_4$.}\label{fig:dodeca15}
\end{figure}

The compositions are the rows of the inflation matrix
\[ M=\begin{pmatrix}1&2&2&2\\0&2&1&0\\1&2&1&1\\1&1&1&1\end{pmatrix} \]
of \cite{MS82} and no other, as Proposition~\ref{prop:forced} requires.  There are
$28\cdot2\cdot10\cdot4=2240$ ways to choose one dissection per tile, $6\cdot1\cdot2\cdot2=24$ up to the
symmetries of the tiles.  Since no dissection is symmetric, a substitution must also say, for each tile
of a dissection, which of the $|\Sym|$ images of the rule applies to it at the next step.  This is the
role of the decorations of \cite{PO00}; we formalise it in Section~\ref{sec:structure}.

\begin{result}[nested rules]\label{res:nested}
Every dissection of $\tau T_4$ contains one sub-collection $T_1+T_3+T_4$ whose union is a copy of
$\tau C$; every dissection of $\tau T_3$ contains two sub-collections whose union is a copy of
$\tau T_4$ and one whose union is a copy of $\tau C$, and the two copies of $\tau T_4$ inside a
dissection of class $0$ are dissected by rules of class $1$, those inside a dissection of class $1$ by
rules of class $0$; a dissection of $\tau T_1$ contains a
copy of $\tau C$ in the classes numbered $2$, $3$ (one copy) and $9$, $10$ (two copies), and none in
the classes $0$, $1$.  All these copies of $\tau C$ are dissected in the same way up to congruence.
\end{result}
The rules of \cite{PO00} are stated for the tiles $z=T_4$, $s=T_3$, $a=T_2$ and for the two parts
$r=C$, $m=E$ of $h=T_1$, which always occur together: $\tau z=\tau r\cup a$, $\tau s=\tau z\cup a$, and
rules for $\tau r$ and $\tau m$, so that $\tau h=\tau r\cup\tau m$.  By Result~\ref{res:nested} the
unions $\tau z=\tau r\cup a$ and $\tau s=\tau z\cup a$ are present in every dissection.  Read as
rules, they ask more: the copy of $\tau r$ inside $\tau h$ exists in four of the six classes of
$\tau T_1$, and the copies of $\tau z$ inside $\tau s$ are dissected by the rule chosen for $\tau z$
only if the classes of $\tau T_3$ and $\tau T_4$ are $(0,1)$ or $(1,0)$.  So $4\cdot2=8$ of the $24$
classes of rule choices are \emph{nested} in this sense.  (Class numbers refer to the file
\texttt{out/rules\_MS.json}; in Figure~\ref{fig:rules} the classes appear in the order $0,1,2,3,9,10$
for $\tau T_1$ and $0,1$ for $\tau T_3$ and $\tau T_4$.)

\begin{remark}[the dissections printed in \cite{KKKA21}]\label{rem:appendix}
Appendix~A of \cite{KKKA21} (``three-fold construction'') is dissection no.~$506$ of our list.  Its
symmetry group has order $2$ and is generated by an improper isometry: the three blocks $T_1+T_4+T_2$
are permuted by the three-fold rotation, but the remaining block $T_2\cup T_4$, which is invariant
as a set, is split into $T_2$ and $T_4$ in a way that is not.  Appendix~B, as we read its vertex
lists, is not a dissection: the tiles (B2), (B6), (B8), (B11) are not congruent to the tiles claimed.
The other seven tiles occur together in exactly one dissection of the list (no.~$886$), which
completes them with tiles using the inner points $\tfrac12(0,\sigma,1)$ and $\tfrac12(-\sigma,-1,0)$
where the appendix prints $c$, $b$, $c$, $c$.
\end{remark}

\section{Volume and Dehn coefficient: necessary, not sufficient}\label{sec:invariants}

\begin{proposition}\label{prop:forced}
A polytope is a union of congruent copies of the composite tiles, $n_1T_1+n_2T_2+n_3T_3+n_4T_4$, in
any positions and with disjoint interiors, for at most one $(n_1,\dots,n_4)$; it is determined by the
volume and the Dehn invariant.  The same holds for the systems $\{T_1',T_2,T_3,T_4\}$ and
$\{\Tb1,T_2,T_3,\Tb4\}$.
\end{proposition}
\begin{proof}
The Dehn invariant of the union is $\bigl(\sum_in_i\delta(T_i)\bigr)\otimes\alpha$, and
$x\otimes\alpha=0$ only for $x=0$, so the volume and the Dehn invariant give the two numbers
$\sum_in_i\vol(T_i)$ and $\sum_in_i\delta(T_i)$ of $\Q(\tau)$.  Their rational and $\tau$ parts (of
$12\vol$ and of $\delta$) are four integer linear forms in $(n_1,\dots,n_4)$, with rows $(4,1,3,2)$,
$(6,2,4,4)$, $(-10,0,5,0)$, $(0,5,-5,-5)$ and determinant $-450$.  The other two systems are obtained
by a unimodular change of tiles.
\end{proof}
For the target $\tau T_i$ this is the derivation of the inflation matrix in \cite{PO00,OP01} and of
$N$ in \cite{AKKK26}.  For a scale $\lambda\in\Zt$ the composition of $\lambda T_i$ is the solution
$n^{(i)}(\lambda)$ of the system with right-hand side $(\lambda^3\vol(T_i),\lambda\,\delta(T_i))$:
the rows of $M$ for $\lambda=\tau$, of $M^k$ for $\tau^k$.

\begin{result}[scales]\label{res:scales}
(i) $n^{(i)}(\lambda)$ has a negative entry, so that $\lambda T_i$ is not a union of composite tiles,
for $\lambda=\sqrt5$ and $i=2,3,4$, and for $\lambda=2$ and $\lambda=3$ with $i=3$.
(ii) $\sqrt5\,T_1$, $2T_1$, $2T_2$, $2T_4$ have the non-negative integer compositions $(1,8,4,8)$,
$(4,4,4,0)$, $(0,4,0,2)$, $(0,4,0,6)$ and no dissection; neither have $3T_1$, $3T_2$, $3T_4$, of
compositions $(11,16,16,0)$, $(0,11,0,8)$, $(0,16,0,19)$.
(iii) $2\tau\,T_2$ and $\sqrt5\,\tau\,T_2$ have dissections, of compositions $(2,10,6,2)$ and $(3,14,7,4)$.
\end{result}
So none of the four tiles inflates by $\sqrt5$, by $2$ or by $3$, and a non-negative forced composition
does not imply a dissection.  The same happens in Section~\ref{sec:mms}.  Whether a stone inflation with a factor outside $\{\tau^k\}$ exists is open:
at $2\tau$ and $\sqrt5\,\tau$ the tile $T_2$ inflates, and the other three cases exceeded our search
budget (\texttt{out/scales\_MS.txt}).

\section{Two remarks of Koca, Koc, Koca and Al-Siyabi}\label{sec:variants}

\paragraph{The tile $T_1'=T_1\cup T_4$.}  It is suggested in \cite{KKKA21}, where its ``relative
frequency'' $\tfrac12$ is the volume of $T_1'$ divided by the sum of the volumes of the four prototiles
$T_1',T_2,T_3,T_4$.  It is convex, with one pentagonal face (Table~\ref{tab:tiles}).
\begin{result}\label{res:ms1}
With the tiles $T_1',T_2,T_3,T_4$: $\tau T_1'$ has $207$ dissections ($104$ classes), $\tau T_2$ has $2$,
$\tau T_3$ has $10$, $\tau T_4$ has $4$, with the compositions $(2,3,3,1)$, $(0,2,1,0)$, $(1,2,1,0)$,
$(1,1,1,0)$ of the matrix given in \cite{KKKA21}; $\dd1=3T_1'+4T_2+T_4$ in $2160$ ways ($19$ classes).
\end{result}

\paragraph{The second tent.}  The tetrahedron $t_6$ has two equilateral faces of edge $\tau$, and $t_5$
can be glued on each in three ways.  Exactly two of the unions $t_5+t_6+t_5$ are five-fold polytopes,
up to congruence: the tent $T_3$ and a tile $\Tf$ with two trapezoidal faces, for which \cite{KKKA21}
write that ``a tiling system [\dots] may be possible''.
\begin{result}\label{res:tent}
(i) $\Tf$ and $T_3$ have the same volume and the same Dehn coefficient.
(ii) With the tiles $T_1,T_2,\Tf,T_4$, neither $\tau\Tf$ nor $\tau T_4$ has a dissection.
(iii) With the five tiles $T_1,T_2,T_3,T_4,\Tf$, every inflated tile has dissections:
$\tau\Tf=T_1+2T_2+T_3+T_4$ in $6$ ways; $\tau T_1$ in $100$ ways, of which $28$ without $\Tf$, $64$ with
one and $8$ with two; $\tau T_2$ in $8$ ways, $6$ of them with one $\Tf$; $\tau T_3$ and $\tau T_4$ as
in Table~\ref{tab:lists}, never with $\Tf$.
\end{result}
So $\Tf$ cannot replace $T_3$ but can be added as a fifth tile; the composition of a region is then
no longer determined, because the two invariants do not separate $T_3$ from $\Tf$.

\section{The modified tiles}\label{sec:mms}

The modified tiles of \cite{AKKK26} are $\Tb1=T_1\cup T_2\cup T_4$, $\Tb2=T_2$, $\Tb3=T_3$,
$\Tb4=T_2\cup T_4$, with
\[ N=\begin{pmatrix}2&2&4&1\\0&2&1&0\\1&1&1&0\\1&2&2&0\end{pmatrix}, \]
obtained from $M$ by the change of tiles, equivalently from the volumes and Dehn coefficients.  We
built $\Tb1$ and $\Tb4$ from the coordinates of \cite{KKKA21}; they are convex and have the
f-vectors, faces, volumes and Dehn coefficients of Table~2 of \cite{AKKK26}.

\begin{theorem}\label{thm:mms}
For dissections into the modified tiles $\Tb1,\Tb2,\Tb3,\Tb4$:
\begin{enumerate}\itemsep1pt
\item[(i)] $\dd1=3\Tb1+\Tb4$ in exactly $40$ ways, forming one class; the symmetry group of each is
  cyclic of order $3$;
\item[(ii)] $\tau\Tb2$, $\tau\Tb3$, $\tau\Tb4$ have $2$, $5$, $6$ dissections, with the compositions of
  the rows $2,3,4$ of $N$;
\item[(iii)] $\tau\Tb1$ has no dissection;
\item[(iv)] $\dd\tau$ has no dissection;
\item[(v)] $\tau^2\Tb2$ and $\tau^2\Tb3$ have $68$ and $995$ dissections, and $\tau^2\Tb1$, $\tau^2\Tb4$
  have more than $3000$ each, with the compositions of the rows of $N^2$.
\end{enumerate}
\end{theorem}
\begin{proof}
Exhaustive search (Theorem~\ref{thm:search}).  The search for (iii) has $280$ nodes.  The search for
(iv) has $112\,553\,017$ nodes when no class is placed more often than its forced number
(Proposition~\ref{prop:forced}); with the second order and without this pruning the two searches have
$734$ and $217\,915\,650$ nodes.  For
(iii) there is a second, independent argument.  A dissection of $\tau\Tb1$ into modified tiles refines
to a dissection into composite tiles, of composition $(2,5,4,3)$ by Proposition~\ref{prop:forced}.
There are $942$ such dissections.  In each we listed the copies of $\Tb1$ and of $\Tb4$ that are unions
of its tiles: no dissection contains two disjoint copies of $\Tb1$ and a copy of $\Tb4$ disjoint from
both.
\end{proof}

\begin{figure}[t]\centering
\fig[0.85\linewidth]{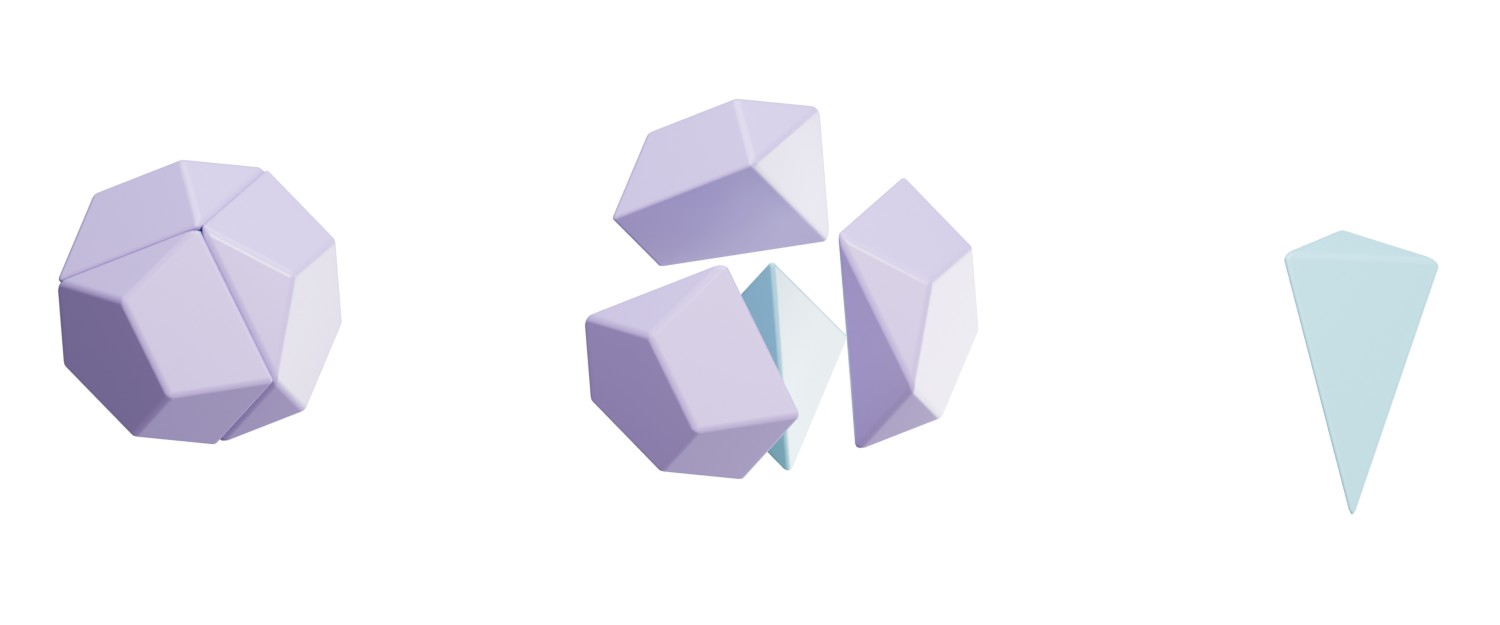}
\caption{The dodecahedron as $3\Tb1+\Tb4$ \cite{AKKK26}, seen along its three-fold axis: assembled,
separated, and the tile $\Tb4$ alone.  $\Tb4$ is the spike of the star cut
(Theorem~\ref{thm:cells}).}\label{fig:propeller}
\end{figure}

\paragraph{Consequences for \cite{AKKK26}.}  The matrix $N$ has non-negative integer entries and the
right eigenvectors, but its first row is not the composition of any dissection, and the identity
$\dd\tau=7\Tb1+3\Tb4+8\Tb2+14\Tb3$ of their equation (23b) holds for volumes and Dehn invariants
only.  The modified tiles are nevertheless a stone-inflation set: by (v) they inflate by $\tau^2$, with
matrix $N^2$, and $\dd{\tau^{2m}}$ is tiled for every $m$.  The statements of \cite{AKKK26} about the
second order are correct: taking $\dd1$ as a fifth tile $D$, $\tau^2\Tb1$ has a dissection with two
copies of $D$ and none with three, and $\tau^2\Tb4$ has one with one copy, which gives the seven
dodecahedra $2+2+2+1$ of $\dd{\tau^2}$.  In (i), the tile $\Tb4$ is invariant under the dihedral group
of order $6$ of \cite{AKKK26}, but the dissection is not: the $40$ dissections are the $20$ positions
of $\Tb4$ (ten axes, two directions) in two mirror-image arrangements of the three $\Tb1$.  We do not
know whether $\dd{\tau^3}$ or $\tau^3\Tb1$ can be dissected into modified tiles.

\section{The cells of the star cut}\label{sec:starcut}

Let $D_0$ be a regular dodecahedron.  Its twelve face planes cut the convex hull $B=\tau^3D_0$ of its
final stellation into $165$ cells of seven congruence classes \cite{SDR}: the core $D_0$, and, in
the names of Goodman-Strauss \cite{GS99}, $30$ chocks $C_0$, $20$ spikes $S_0$, $12+12$ hats $H_1,H_0$
and $60+30$ wedges $W_1,W_0$, with $H_1=\tau H_0$ and $W_1=\tau W_0$ up to congruence.  These are the
seven cells of Kramer \cite{Kramer82}.  With $D_0=\tau^{-3}\dd1$, the hull $B$ is $\dd1$ in our
coordinates and the cells are five-fold polytopes with vertices in $\M$.

\begin{theorem}\label{thm:cells}
(i) $T_2\cong\tau^3W_0$, $T_3\cong\tau^3H_0$ and $\Tb4\cong\tau^2S_0$: the wedge, the hat and the spike.
(ii) Every cell of the star cut, scaled by $\tau^3$, is a union of composite tiles, and a union of
modified tiles, with the compositions and numbers of dissections of Table~\ref{tab:cells}.
\end{theorem}

\begin{table}[t]\centering\small
\begin{tabular}{@{}llrrlrr@{}}\toprule
 & \multicolumn{3}{c}{composite tiles} & \multicolumn{3}{c}{modified tiles}\\\cmidrule(lr){2-4}\cmidrule(l){5-7}
cell $\times\,\tau^3$ & composition & ways & classes & composition & ways & classes\\\midrule
$W_0$ wedge & $T_2$ & $1$ & $1$ & $\Tb2$ & $1$ & $1$\\
$H_0$ hat & $T_3$ & $1$ & $1$ & $\Tb3$ & $1$ & $1$\\
$W_1$ & $2T_2+T_3$ & $2$ & $1$ & $2\Tb2+\Tb3$ & $2$ & $1$\\
$H_1$ & $T_1+2T_2+T_3+T_4$ & $10$ & $2$ & $\Tb1+\Tb2+\Tb3$ & $5$ & $1$\\
$S_0$ spike & $T_1+3T_2+2T_3+T_4$ & $18$ & $3$ & $\Tb1+2\Tb2+2\Tb3$ & $6$ & $1$\\
$D_0$ core & $3T_1+4T_2+4T_4$ & $1680$ & $15$ & $3\Tb1+\Tb4$ & $40$ & $1$\\
$C_0$ chock & $3T_1+5T_2+4T_3+4T_4$ & $7984$ & $2005$ & $3\Tb1+\Tb2+4\Tb3+\Tb4$ & $44$ & $11$\\\bottomrule
\end{tabular}
\caption{The seven cells of the star cut as unions of tiles (Theorem~\ref{thm:cells}); complete
lists.}\label{tab:cells}
\end{table}

\begin{figure}[t]\centering
\fig[0.47\linewidth]{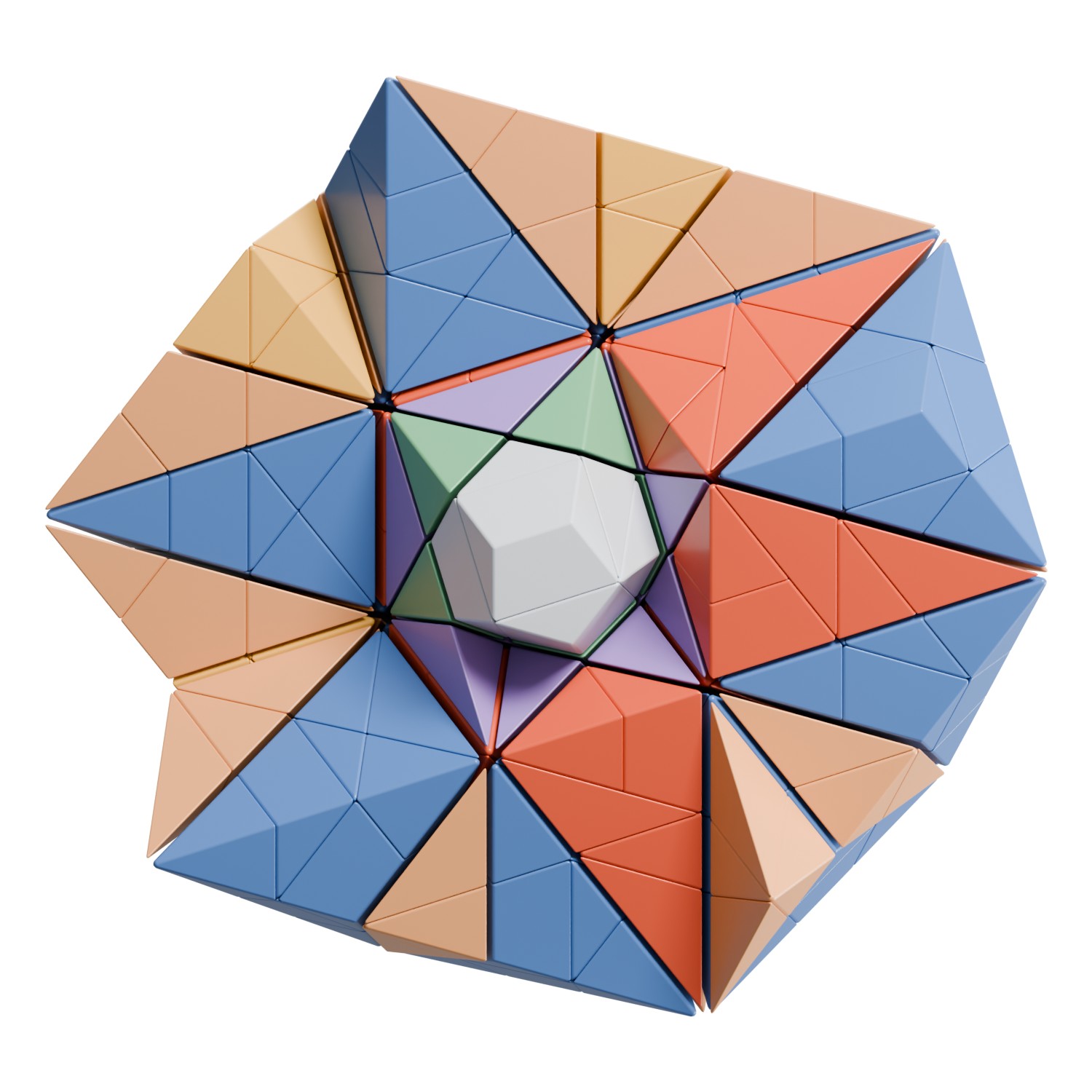}\hfill\fig[0.47\linewidth]{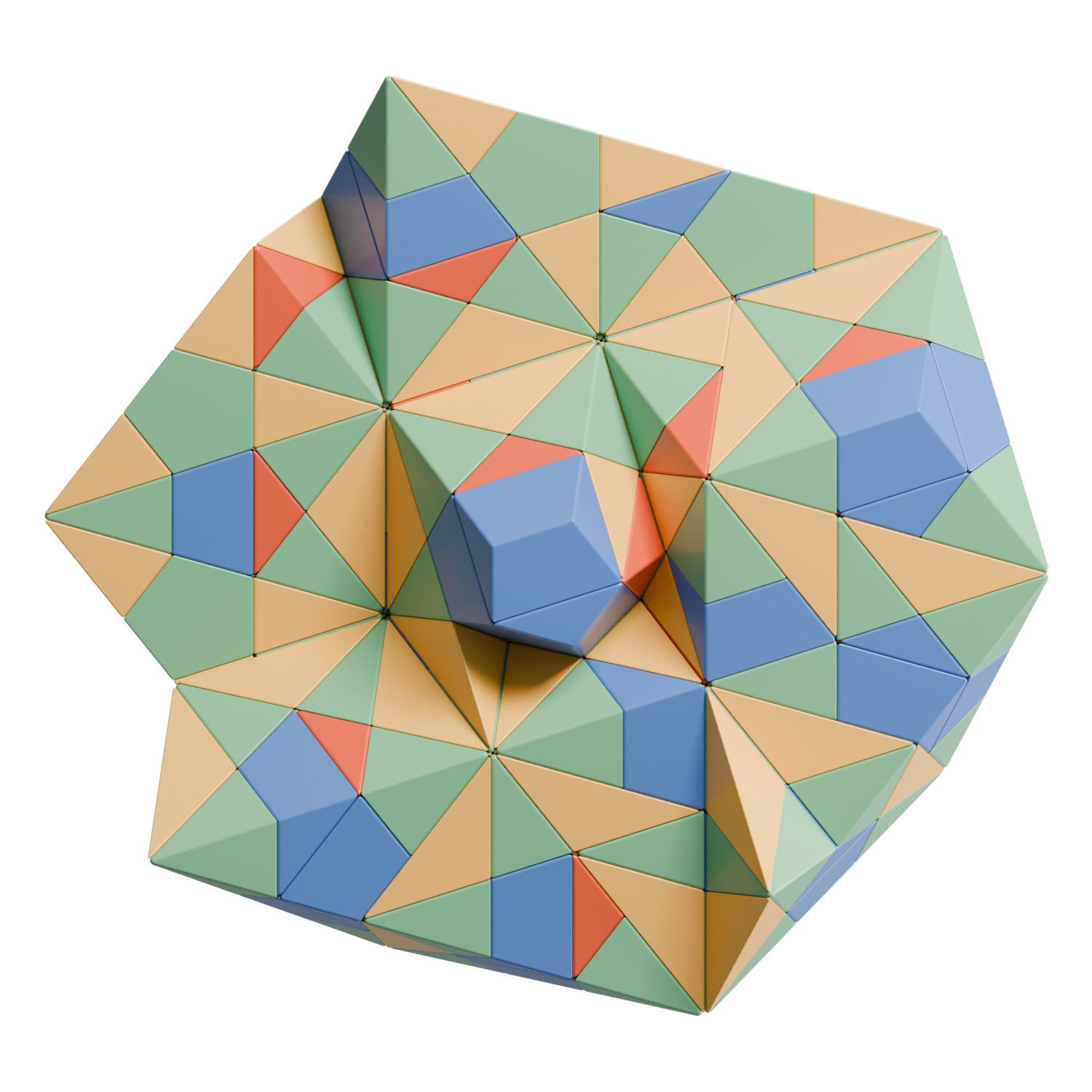}
\caption{The star cut of $\dd{\tau^3}$, cut open, with every cell dissected into composite tiles ($913$
tiles in all).  Left: coloured by cell (core light grey with its dissection $3T_1+4T_2+4T_4$ visible,
hats green and amber, wedges purple and orange, spikes red, chocks blue), cells slightly apart.  Right:
the same tiles coloured by tile class.}\label{fig:starcut}
\end{figure}

\begin{figure}[t]\centering
\fig[0.8\linewidth]{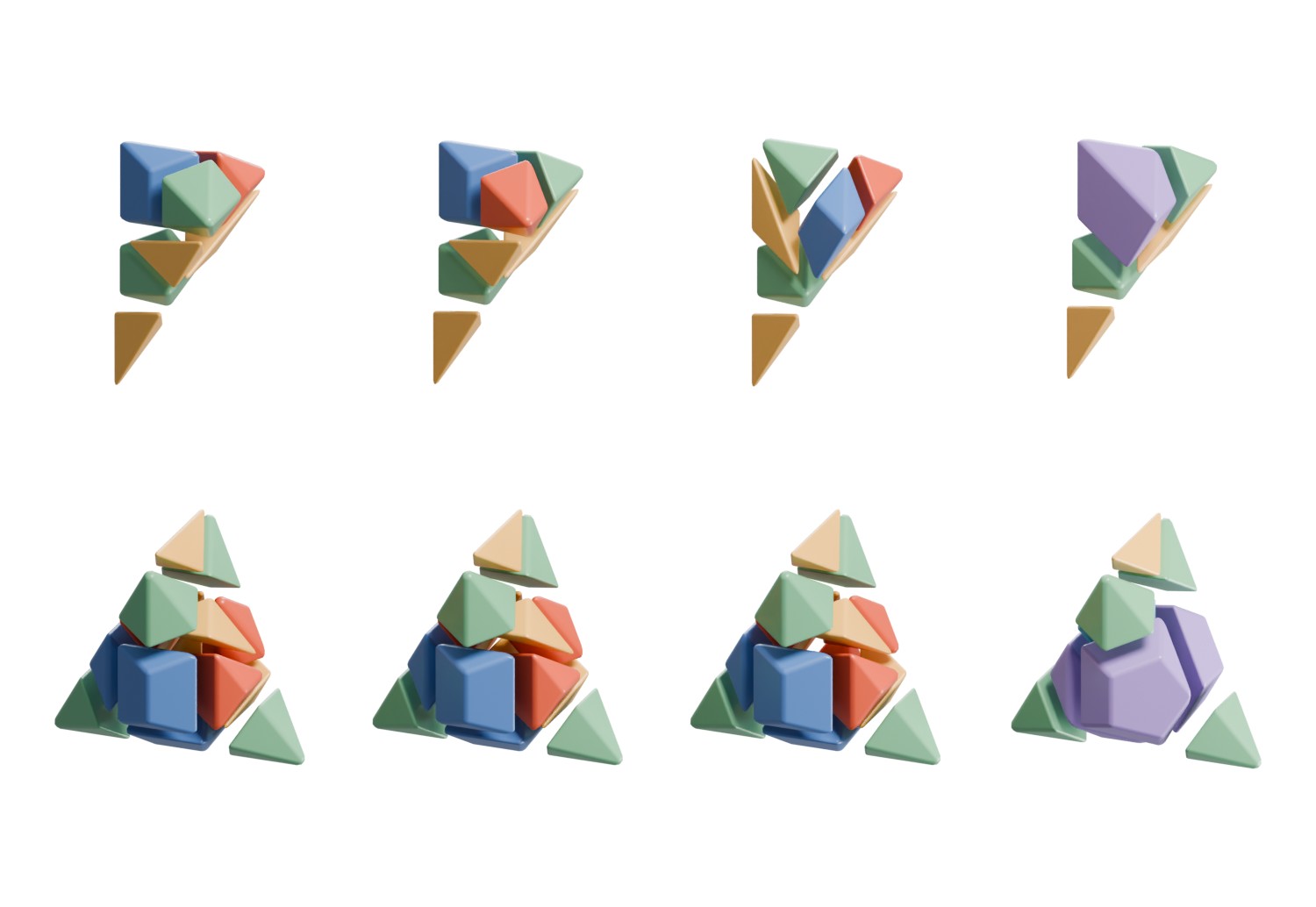}
\caption{Cells as unions of tiles.  Top: the spike $\tau^3S_0$, its three classes in composite tiles and
its dissection $\Tb1+2T_2+2T_3$.  Bottom: the chock $\tau^3C_0$, three of its $2005$ classes in composite
tiles and one of its $11$ classes in modified tiles ($\Tb1$ purple, $\Tb4$ teal).}\label{fig:cells}
\end{figure}

\begin{corollary}\label{cor:starcut}
(i) The star cut of $\dd{\tau^3}$ refines to a dissection into $913$ composite tiles
(Figure~\ref{fig:starcut}).
(ii) The small stellated dodecahedron $\dd1\cup12\,T_3$, the great dodecahedron (with $30\,T_2$ more) and
the great stellated dodecahedron (with $20$ copies of $\tau\Tb4$ more) are unions of composite tiles,
and of modified tiles.
(iii) Every finite stage of the Dodecafoam of \cite{GS99} refines to a dissection into composite tiles
of a single size.
\end{corollary}
\begin{proof}
(i) and (ii) follow from the theorem, the three stellations being unions of cells.  (iii) A stage of the
Dodecafoam is a dissection of $B$ into cells scaled by powers $\tau^{-k}$, $0\le k\le k_0$; scaling by
$\tau^{3+k_0}$ makes every piece $\tau^{3+j}A$ with $A$ a cell and $j\ge0$, a union of tiles $\tau^jT_i$,
hence of unit tiles since the composite tiles inflate.
\end{proof}
In \cite{AKKK26} the dodecahedron is called the unique polyhedron with icosahedral symmetry that is
tiled by the modified tiles.  This holds among convex polyhedra: a convex union of five-fold tiles has
all its facets normal to five-fold axes, and with icosahedral symmetry it is a dodecahedron.  By (ii)
it fails without convexity.  In the Dodecafoam the dodecahedra of all sizes are left whole; the
composite tiles dissect each of them as $3T_1+4T_2+4T_4$.

\section{Marked substitutions and the dodecahedral structure}\label{sec:structure}

\begin{definition}\label{def:marked}
A \emph{frame} of a tile is a pair $(g,t)\in G\times\M$ with tile $=gT_c+t$; a tile of class $c$ has
$|\Sym T_c|$ frames.  A \emph{marked substitution} $\rho$ consists of a dissection of $\tau T_c$ for
each class $c$, with a frame $(g_i,t_i)$ chosen for each of its tiles $i$.  A \emph{marked tile}
$(c,g,u,n)$ is the set $\tau^n gT_c+u$, $u\in\M$; its \emph{children} are the marked tiles
$(c_i,\,gg_i,\,u+\tau^{n-1}g\,t_i,\,n-1)$.  Iterating down to $n=0$ gives the \emph{hierarchical
dissection} of the marked tile into unit tiles, which we call a \emph{supertile} of level $n$ of $\rho$.
Two marked substitutions are \emph{equivalent} if one is obtained from the other by replacing each
prototile $T_c$ by its image under a symmetry $s_c\in\Sym(T_c)$; they have the same supertiles up to
these symmetries.
\end{definition}
Everything is integer arithmetic on the six coordinates of $u$.  The numbers of tiles of
$\dd{\tau^n}$ are $(3,4,0,4)M^n$; they are the totals behind equations (33)--(36) of \cite{KKKA21}
(for $n=5$: $2213$, $7116$, $4408$, $2738$).  A choice of dissections up to the symmetries of the tiles
is one of the $24$ \emph{rule shapes}; a shape has $51\,200\cdot160\cdot2560\cdot640\approx1.3\cdot10^{13}$
choices of frames, the numbers of frames of the children of the four rules.

By Proposition~\ref{prop:forced}, a dissection of $\tau^2T_i$ into composite tiles and copies $D$ of
$\dd1$ contains at most one $D$ for $i=1,3,4$ and none for $i=2$; such dissections with one $D$ exist
for $i=1,3,4$ (search with five prototiles), in agreement with equation (28) of \cite{KKKA21}.

\begin{result}[two rule shapes]\label{res:two}
Call a rule shape \emph{dodecahedral} if, for each $i\in\{1,3,4\}$, frames can be chosen for the
children of the rule of $\tau T_i$ so that the supertile $\tau^2T_i$ contains a dodecahedron $\dd1$ as
a union of tiles.  Exactly two of the $24$ rule shapes are dodecahedral: the classes $(9,0,1,0)$ and
$(3,0,1,0)$ of the rules of $(\tau T_1,\tau T_2,\tau T_3,\tau T_4)$.  Both are nested in the sense of
Result~\ref{res:nested}.  In each case the condition bears on one child only, of class $1$, whose
frame must be one of $4$ of its $8$ frames; for the shape $(9,0,1,0)$ and $i=1$ the other $4$ frames
give a dodecahedron in a second position.  The frames with the property number $3.4\cdot10^{12}$
for the shape $(9,0,1,0)$ and $1.7\cdot10^{12}$ for $(3,0,1,0)$ (\texttt{out/shapes.txt}).
\end{result}
So the dodecahedra determine the rules of $\tau T_3$ and $\tau T_4$, leave two rules for $\tau T_1$,
and leave almost all the frames free.  We call \emph{dodecahedral substitution} a marked substitution
of one of the two shapes whose frames have the property of Result~\ref{res:two}.  The supertile of
every marked tile of class $1$, $3$ or $4$ and level $n\ge2$ then contains a $\dd1$ inside each of
its descendants of level $2$ and class $1$, $3$, $4$; we call these dodecahedra \emph{structural}.

\begin{theorem}[density]\label{thm:density}
In a supertile of a dodecahedral substitution the structural dodecahedra have pairwise disjoint
interiors.  As the level tends to infinity, their number per unit volume tends to
$(36\tau-58)/5=0.04984\ldots$, and the fraction of the volume they occupy to
\[ \tau^{-2}=2-\tau=0.381966\ldots \]
\end{theorem}
\begin{proof}
Two structural dodecahedra lie in different supertiles of level $2$, which have disjoint interiors.
The number of structural dodecahedra in $\tau^nT_j$ is the number of tiles of classes $1,3,4$ at level
$2$, that is $e_jM^{n-2}(1,0,1,1)^{\!\top}$.  $M$ is primitive with Perron eigenvalue $\tau^3$, left
eigenvector $\ell$ and right eigenvector the volumes $V$; normalising $\ell\cdot V=1$, the number of
tiles of class $c$ per unit volume tends to $\ell_c$, and
\[ \ell=\tfrac15\,(14-8\tau,\ 12\tau-16,\ 28-16\tau,\ 28\tau-44). \]
The density of structural dodecahedra is $\tau^{-6}(\ell_1+\ell_3+\ell_4)=(36\tau-58)/5$, and multiplied
by $\vol\dd1=(7\tau+4)/2$ it gives $2-\tau$.
\end{proof}
The theorem does not depend on the frames.  It counts the structural dodecahedra; whether other unions
of tiles are dodecahedra $\dd1$ does depend on them (Result~\ref{res:census}).

\section{The window of the projection class selects one marked substitution}\label{sec:window}

\paragraph{The module of the vertices.}  The sums $e+e'$ of two adjacent five-fold directions are
two-fold vectors of length $2\tau$ in doubled coordinates, and the differences $e-e'$ are two-fold
vectors of length $2$; these $60$ vectors are the edge vectors of the golden tetrahedra.  They generate
\[ F=\{x\in\M:\ a_1+a_2+a_3\ \text{and}\ b_1+b_2+b_3\ \text{are even}\}, \]
a submodule of index $4$ in $\M$, invariant under $G$ and under multiplication by $\tau$.  Let
$e_1,\dots,e_6$ be five-fold vectors, one on each axis.  The six vectors $(e_i,\tau e_i^\ast)$ of $\R^6$
are pairwise orthogonal and of equal length, so $e_i$ and $e_i^\ast$ are, up to scale, the two
projections of the basis of the lattice $\Z^6$ in the icosahedral cut and project scheme, and $F$ is
the projection of the root lattice $D_6=\{n\in\Z^6:\sum n_i\ \text{even}\}$.

\begin{lemma}\label{lem:coset}
For every marked substitution, the vertices of a supertile lie in one coset of $F$.
\end{lemma}
\begin{proof}
The vertices of a tile lie in one coset, because its edges are in $F$.  In each of the $44$ dissections
of the tiles $\tau T_i$ (Theorem~\ref{thm:lists}), the vertices of all the tiles lie in the coset of the
vertices of $\tau T_i$ (\texttt{out/proj.txt}).  Since $F$ is invariant under $G$ and $\tau$, the
vertices of the children of a marked tile lie in the coset of its own vertices, and the statement
follows by induction on the level.
\end{proof}

\paragraph{The window.}  The canonical tilings $T^{\ast(2F)}$ of \cite{KP94,PHK00} are tilings by the six
golden tetrahedra.  Their vertices are the projections of the points of a translate of $D_6$ whose
image in the internal space lies in the window, and the window is the projection of the Voronoi cell
of $D_6$, a triacontahedron whose edges are the projections of the basis vectors
\cite[Section~1.2]{PHK00}.  In our coordinates the vertices are the points $x$ of a coset of $F$
with $x^\ast\in s+W$ for some $s\in\R^3$, where
\[ W=\Bigl\{\sum_{i=1}^6t_ie_i^\ast:\ |t_i|\le\tfrac12\Bigr\}
    =\bigl\{y:\ |a^\ast\!\cdot y|\le2\ \text{for the $15$ two-fold vectors $a$ of length $2\tau$}\bigr\} \]
has volume $20$, the lattice $\{(x,x^\ast):x\in F\}$ of $\R^6$ having covolume $80\sqrt5$.  The edges of
the tetrahedra are the projected roots of $D_6$, of lengths $2$ and $2\tau$ here, so the scale is
that of our tiles.  The tilings of the \emph{projection class} $T^{(MS)}$ of \cite{KP94,PO00} are
obtained from the tilings $T^{\ast(2F)}$ by uniting tetrahedra into composite tiles, and their window
is $W$ \cite[Figure~2]{OP01}.

\begin{lemma}[window test]\label{lem:test}
Let $X$ be the set of vertices of finitely many tiles of a tiling of the projection class.  Then, for
each of the $15$ two-fold vectors $a$ of length $2\tau$,
\[ \max_{x\in X}\,(a\cdot x)^\ast-\min_{x\in X}\,(a\cdot x)^\ast<4. \]
\end{lemma}
\begin{proof}
The vertices of the composite tiles are vertices of the underlying tiling $T^{\ast(2F)}$, and
$(a\cdot x)^\ast=a^\ast\!\cdot x^\ast$, so the difference is at most $4$ if $X^\ast\subset s+W$.  Every
finite patch of a tiling of the class occurs in a tiling for which no point of the lattice has its
star image on the boundary of $s+W$; there $X^\ast$ lies in the interior of $s+W$, and the inequality
is strict.
\end{proof}
We say that a finite set of tiles \emph{passes the window test} if its vertices satisfy these $15$
inequalities.  The numbers compared are in $\Zt$, so the test is exact.

\begin{result}[selection]\label{res:selection}
(i) \emph{The dissections.}  Of the six classes of dissections of $\tau T_1$, the classes $3$ and $9$
pass the window test; in the classes $0$, $1$, $2$, $10$ one of the differences is equal to $4$.  All
dissections of $\tau T_2$, $\tau T_3$, $\tau T_4$ pass.  Of the $15$ classes of dissections of $\dd1$ one
passes: the class of $60$ dissections with three inner vertices, which contains the three-fold
construction of \cite{KKKA21} (Remark~\ref{rem:appendix}); in the other $14$ a difference is equal to
$4$.

(ii) \emph{Level $2$.}  For the $8$ rule shapes with class $3$ or $9$ for $\tau T_1$, frames for which
the four supertiles of level $2$ pass exist only for the shapes $(3,0,1,0)$, $(3,0,1,1)$ and
$(9,0,1,0)$.

(iii) \emph{Levels $3$ to $6$.}  An exhaustive search over these frames leaves $16$ marked
substitutions whose supertiles of all levels $\le6$ pass.  They have the shape $(9,0,1,0)$ and are
equivalent: they form one orbit under the symmetries of the tiles that preserve the four rules,
which are groups of orders $4$, $2$, $2$, $1$.

(iv) The supertiles of these substitutions pass at every level up to $12$; the largest of the
differences increases with the level, from $3.708$ at level $2$ to $3.9976$ at level $12$.
\end{result}
We write $\rho_\star$ for the marked substitution of (iii); its rules, with their frames, are in the
file \texttt{out/marked.json}.  In Figure~\ref{fig:rules} they are the fifth dissection of the top row
and the first, third and fourth of the bottom row.

\begin{theorem}\label{thm:po}
A marked substitution all of whose supertiles occur in tilings of the projection class is equivalent
to $\rho_\star$.  In particular the inflation of the decorated tiles of \cite{PO00} is $\rho_\star$.
\end{theorem}
\begin{proof}
The supertiles of such a substitution pass the window test (Lemma~\ref{lem:test}), and by
Result~\ref{res:selection} only the substitutions equivalent to $\rho_\star$ do.  In \cite{PO00} the
decoration of a tile breaks all its symmetries, so a decorated tile is a marked tile; there is one
decorated prototile and one rule for each of $a$, $s$, $z$, $h$; and the inflation acts within the
projection class, so its supertiles occur there.
\end{proof}
This locates the rule of the projection class in the lists of Section~\ref{sec:lists}, and it settles
the frames that the dodecahedra leave free: of the $3.4\cdot10^{12}$ choices of
Result~\ref{res:two}, sixteen equivalent ones remain.  Frames chosen for the dodecahedra alone fail.
With the lowest admissible frame for each child, $\tau^3T_1$ has two vertices with
$a\cdot(x-y)=8+6\tau$, whose conjugate $14-6\tau=4.29$ exceeds $4$, and it has vertices at distance
$\tau^{-1}$ from each other (\texttt{out/proj.txt}).

\begin{figure}[tp]\centering
\fig[0.47\linewidth]{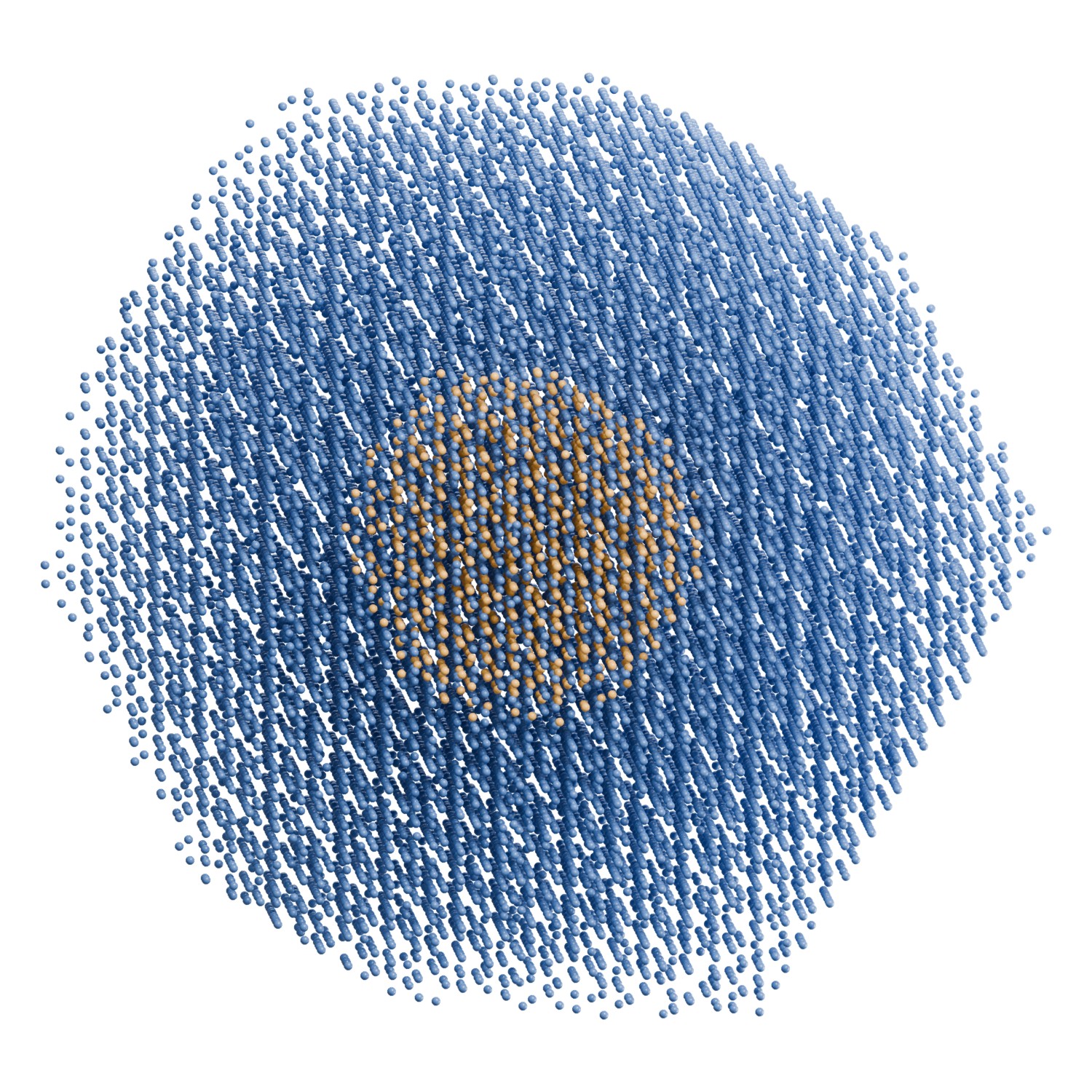}\hfill\fig[0.47\linewidth]{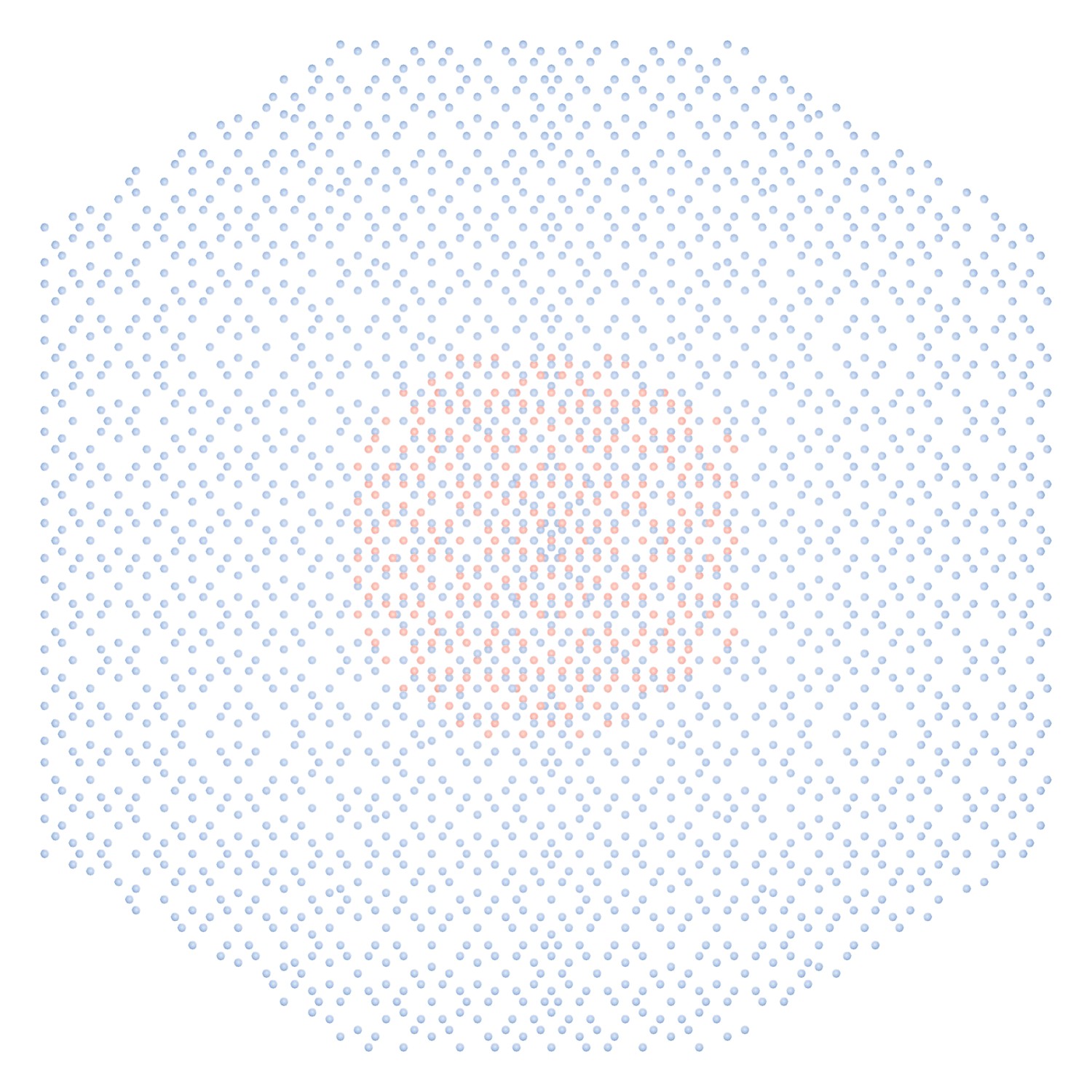}
\caption{Star images for the dissection of $\dd{\tau^6}$ by $\rho_\star$.  Left: the vertices (blue),
which fill a triacontahedron, and the centres of the $2213$ dodecahedra $\dd1$ (gold), cut by a plane
through the origin.  Right: the points within $0.12$ of the plane normal to a two-fold axis, seen along
that axis (vertices blue, centres red).}\label{fig:window}
\end{figure}

\begin{result}[the substitution $\rho_\star$]\label{res:model}
(i) $\rho_\star$ is a dodecahedral substitution.  The dodecahedron of $\tau^2T_i$, $i=1,3,4$, is dissected
by a dissection of the class of Result~\ref{res:selection}(i).

(ii) In the supertiles $\tau^nT_i$, $n\le6$, no two vertices are closer than $1$; in particular no
vertex lies inside an edge of length $1$ or $\tau$ of a tile.

(iii) The supertile $\tau^6T_1$ has $10\,405$ tiles and $6784$ vertices.  The translations $s$ for
which $s+W$ contains the star images of all the vertices form a set of diameter $0.07$; let $s_0$ be
its centre.  The coset of the
vertices has $6792$ points in the supertile with star image in $s_0+W$: the $6784$ vertices and $8$
points on the boundary of the supertile.

(iv) The centres of the $331$ dodecahedra $\dd1$ of $\tau^6T_1$ lie in one coset of $F$, which is not that
of the vertices.  Their star images lie in a translate $s_1+\tau^{-2}W$, with $|s_1-s_0|<0.01$, and
they are all the points of their coset in the supertile with star image in $s_1+\tau^{-2}W$.
\end{result}
By Theorem~\ref{thm:po} the vertices of the tilings generated by $\rho_\star$ belong to a model set
with window $W$, and (iii) shows that in a supertile they are all of it
(Figure~\ref{fig:window}).  Part (iv) indicates that the centres of the
dodecahedra form the model set with window $\tau^{-2}W$; we have not proved it.  It agrees with
Theorem~\ref{thm:density}: a model set over $F$ with a window of volume $v$ has $v/(80\sqrt5)$ points
per unit volume of doubled coordinates, which gives $2/\sqrt5$ vertices and
$2\tau^{-6}/\sqrt5=(36\tau-58)/5$ centres per unit volume in the units of \cite{KKKA21}.  There is one
dodecahedron for $\tau^6$ vertices.

A supertile $\tau^3T_1$ of $\rho_\star$ has a tile of class $1$ in its interior, so increasing unions of
supertiles are tilings of $\R^3$; all their patches occur in the projection class, to which they
therefore belong.  Conversely every tiling of the projection class is, by the deflation of \cite{PO00},
a union of supertiles of level $2$.
\begin{corollary}\label{cor:proj}
In a tiling of the projection class, every supertile of level $2$ and class $1$, $3$ or $4$ contains a
dodecahedron $\dd1$, dissected into $3T_1+4T_2+4T_4$ as in the three-fold construction of
\cite{KKKA21}.  These dodecahedra have pairwise disjoint interiors and occupy the fraction $\tau^{-2}$
of space.
\end{corollary}
\begin{proof}
Theorem~\ref{thm:po}, Result~\ref{res:model}(i) and Theorem~\ref{thm:density}; the tiles have the same
frequencies in all the tilings of the class.
\end{proof}

\begin{figure}[t]\centering
\fig[0.9\linewidth]{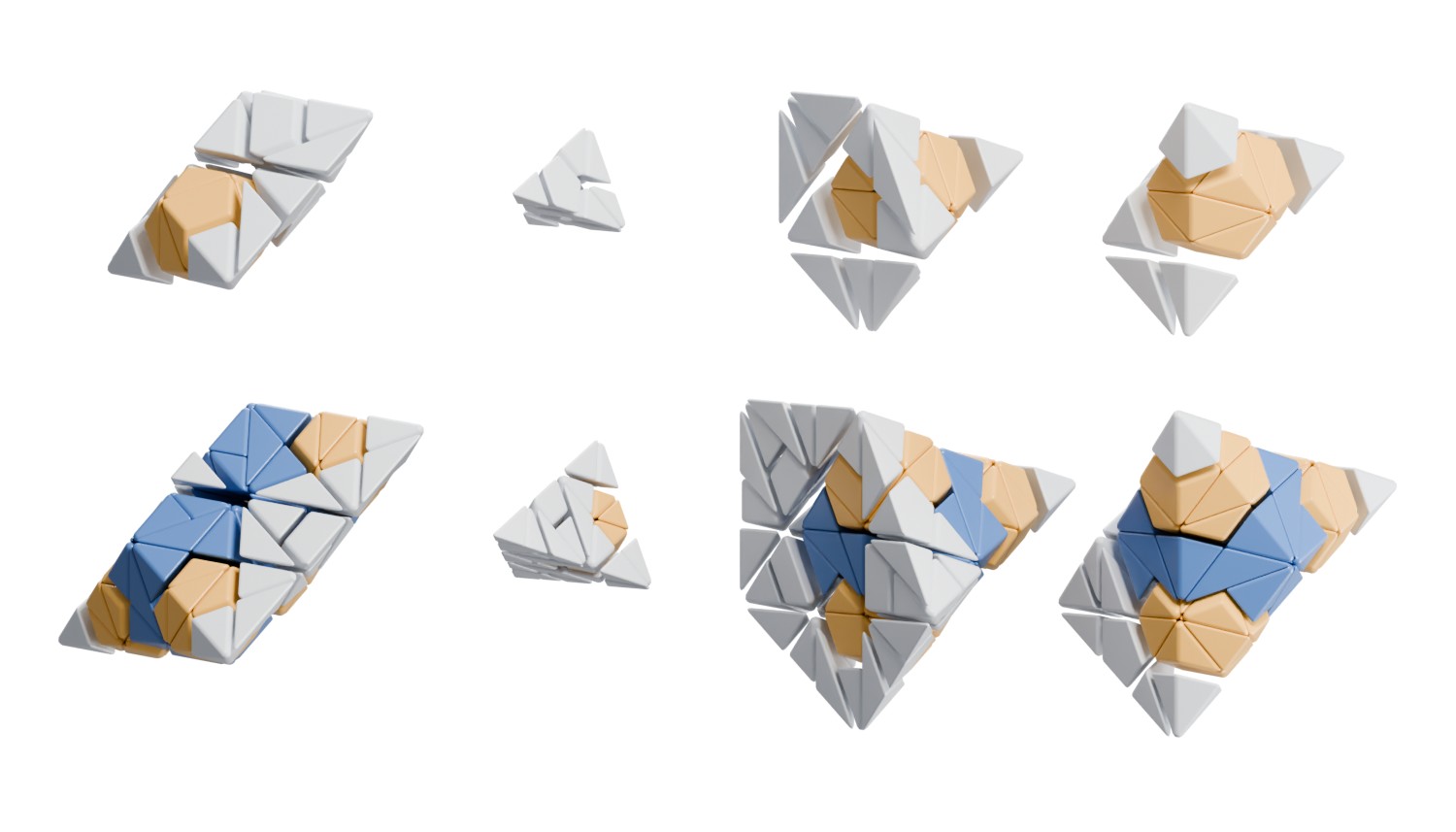}
\caption{Supertiles of $\rho_\star$.  Top: $\tau^2T_1$, $\tau^2T_2$, $\tau^2T_3$, $\tau^2T_4$; the tiles
forming a dodecahedron $\dd1$ are gold and kept together, the others grey and moved apart.  Bottom:
$\tau^3T_i$, with the dodecahedra $\dd\tau$ in blue.}\label{fig:supertiles}
\end{figure}

\begin{figure}[tp]\centering
\fig[0.74\linewidth]{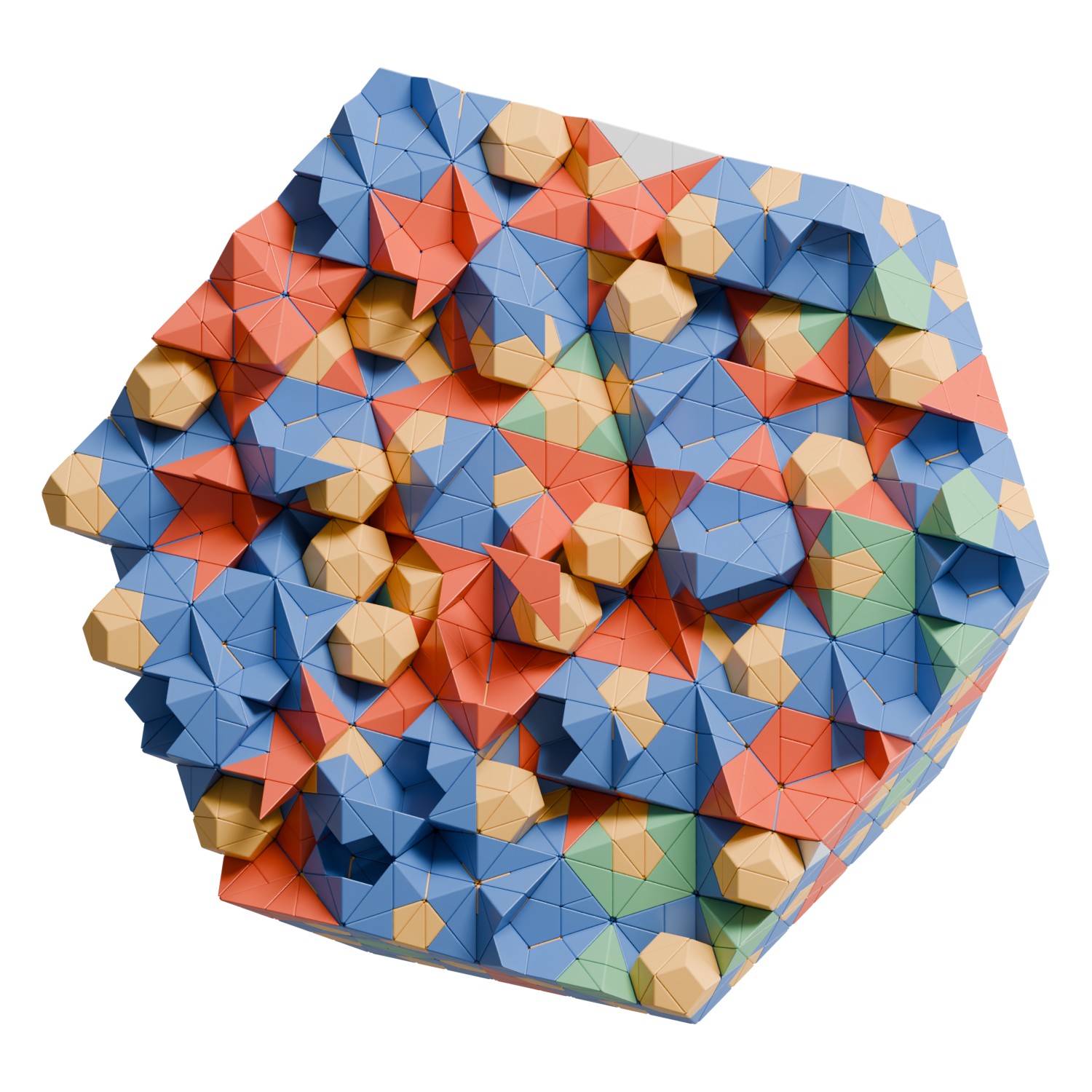}
\caption{The dissection of $\dd{\tau^5}$ by $\rho_\star$ ($16\,475$ tiles), cut open.  Each tile has the
colour of the smallest dodecahedron containing it: $\dd1$ gold, $\dd\tau$ blue, $\dd{\tau^2}$ red,
$\dd{\tau^3}$ green; grey: in no dodecahedron.  The cut removes whole
dodecahedra.}\label{fig:structure}
\end{figure}

\begin{figure}[tp]\centering
\fig[0.74\linewidth]{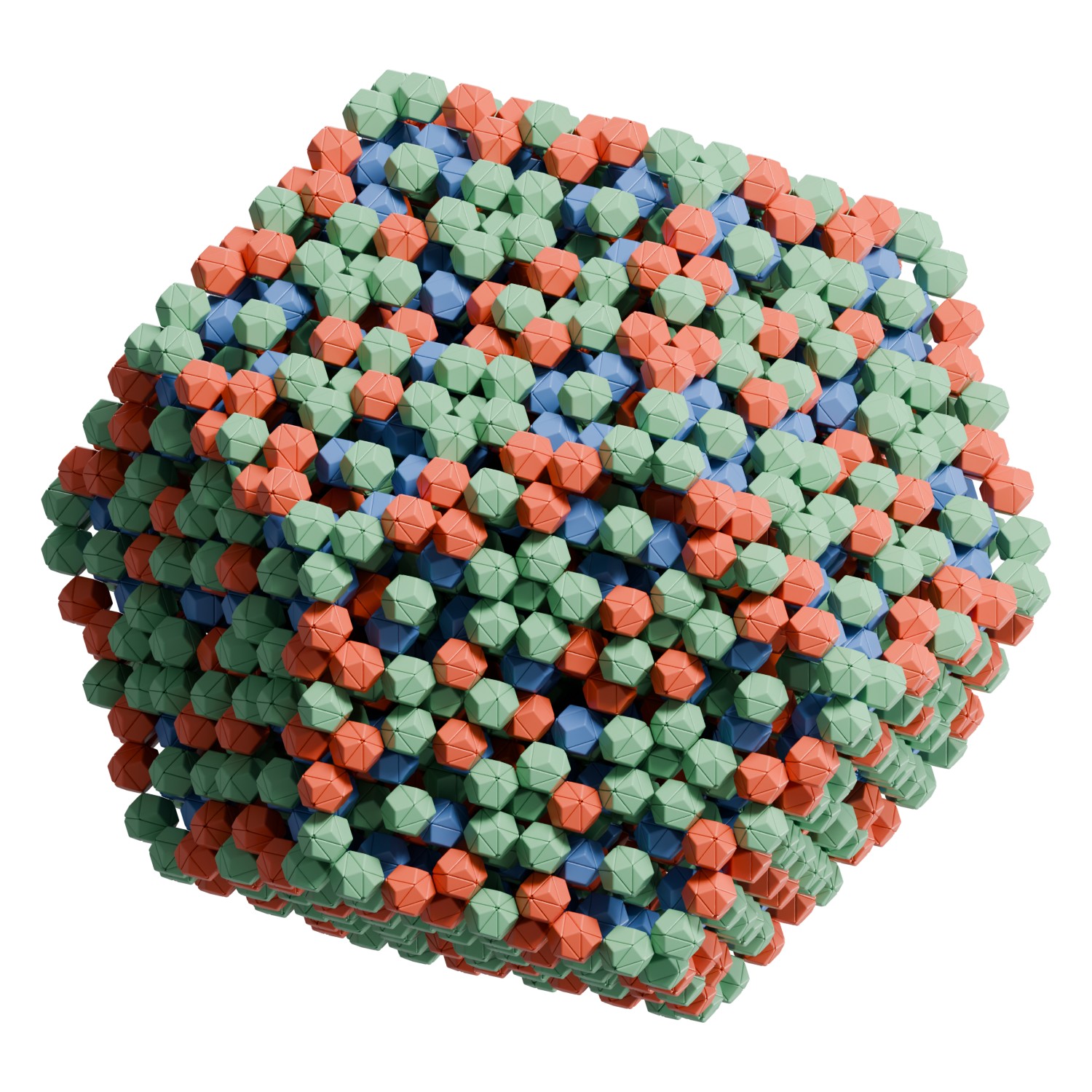}
\caption{The $2213$ dodecahedra $\dd1$ of $\dd{\tau^6}$, each with its $11$ tiles, coloured by the
class of the supertile that contains it: $\tau^2T_1$ blue ($525$), $\tau^2T_3$ green ($1038$),
$\tau^2T_4$ red ($650$).  They fill the fraction $0.383$ of the volume; the limit is
$\tau^{-2}$.}\label{fig:dodecahedra}
\end{figure}

\paragraph{Census.}  The dodecahedron $\dd1$ of the supertile $\tau^2T_1$ of $\rho_\star$ is a set of $11$
marked tiles; its $n$-th inflation is a dissection of $\dd{\tau^n}$ that occurs in the tilings of
$\rho_\star$.
\begin{result}[census]\label{res:census}
The dodecahedra $\dd{\tau^k}$ that are unions of unit tiles of this dissection of $\dd{\tau^n}$ are
counted in Table~\ref{tab:census}.  For $n\le6$ every $\dd1$ is structural: there are $7$, $31$,
$125$, $525$, $2213$ of them, one in each supertile $\tau^2T_1$, $\tau^2T_3$, $\tau^2T_4$ (for $n=6$:
$525+1038+650$).  The same holds in the supertiles $\tau^nT_i$, $n\le5$.  In $\dd{\tau^5}$,
$16\,403$ of the $16\,475$ tiles belong to a dodecahedron of some size $\tau^0,\dots,\tau^3$.
\end{result}

\begin{table}[t]\centering\small
\begin{tabular}{@{}lrrrrr@{}}\toprule
 & tiles & $\dd1$ & $\dd\tau$ & $\dd{\tau^2}$ & $\dd{\tau^3}$\\\midrule
$\dd{\tau^2}$ & $213$ & $7$ & $0$ & & \\
$\dd{\tau^3}$ & $913$ & $31$ & $20$ & $0$ & \\
$\dd{\tau^4}$ & $3883$ & $125$ & $61$ & $24$ & $6$\\
$\dd{\tau^5}$ & $16\,475$ & $525$ & $360$ & $104$ & $28$\\
$\dd{\tau^6}$ & $69\,831$ & $2213$ & & & \\\bottomrule
\end{tabular}
\caption{Census of the dodecahedra that are unions of tiles, for $\rho_\star$ (Result~\ref{res:census}).
A dodecahedron is counted when its $20$ vertices are vertices of tiles, no tile straddles its boundary,
and the tiles inside have the composition forced by Proposition~\ref{prop:forced}.}\label{tab:census}
\end{table}

The census counts every dodecahedron, those of different sizes overlapping; the numbers
$10\,\dd1+7\,\dd\tau$ in $\dd{\tau^3}$ and $240\,\dd1+95\,\dd\tau$ in $\dd{\tau^5}$ of \cite{KKKA21}
are a bookkeeping of one hierarchy into disjoint pieces.  The inflation of a structural $\dd1$ is a
$\dd\tau$, so $\dd{\tau^n}$ contains at least $7$, $31$, $125$ dodecahedra $\dd\tau$ for $n=3,4,5$; the
others in the table are not unions of supertiles of level $1$.  The numbers of dodecahedra of edge
$\tau$ and more depend on the frames, unlike those of the structural $\dd1$, which continue $9359$,
$39\,619$, $167\,787$, $710\,689$ for $n=7,\dots,10$.  Figures~\ref{fig:supertiles}--\ref{fig:dodecahedra}
show the supertiles and the dissections of $\dd{\tau^5}$ and $\dd{\tau^6}$.

\FloatBarrier
\section{Discussion}\label{sec:discussion}

\paragraph{The lists.}  The inflation matrix of the composite tiles is forced by the two invariants.
The lists give what the matrix does not: $2240$ choices of rules in $24$ shapes, of which $8$ are
nested, $2$ admit the dodecahedra, and one, with one marking, is that of the projection class.  They
also contain compositions that satisfy both invariants and belong to no dissection: the first row of
$N$, and the cases of Result~\ref{res:scales}.  For five-fold polytopes, whether a composition is
realised is a finite computation.

\paragraph{The star cut.}  The star cut leaves the dodecahedron whole and the composite tiles cut it
into eleven pieces.  The Dodecafoam keeps the dodecahedra of every size; in the tilings of
Section~\ref{sec:window} each of them is dissected again, and those of edge $1$ have the density of
Theorem~\ref{thm:density}.

\paragraph{Limits.}  The search is exhaustive and its cost grows with the number of tiles of the
target: the non-existence for $\dd\tau$ ($49$ composite tiles, $32$ modified ones) took $10^8$ nodes,
and targets with more than about a hundred tiles are reached only through hierarchies.  Non-convex
tiles, such as $E$, are outside Lemma~\ref{lem:axes}.  Result~\ref{res:selection} is exhaustive over the
frames, and Theorem~\ref{thm:po} uses the properties of the decorated inflation as they are stated in
\cite{PO00}; we have not compared its decorations with our frames figure by figure.

\paragraph{Open questions.}
\begin{enumerate}\itemsep1pt
\item Is $\dd{\tau^3}$ a union of modified tiles?  Is there a structural reason why they inflate by
  $\tau^2$ and not by $\tau$?
\item Prove from the rules of $\rho_\star$ that the centres of its dodecahedra are the model set of
  window $\tau^{-2}W$ (Result~\ref{res:model}), and find the windows of the vertices of each class of
  tile.
\item What are the star images of the vertices for the other marked substitutions, for instance the
  dodecahedral ones of shape $(3,0,1,0)$?  They lie in one coset of $F$ (Lemma~\ref{lem:coset}) and
  are bounded.
\item Does a stone inflation of the composite tiles exist with a factor that is not a power of $\tau$
  (Result~\ref{res:scales})?
\item Four dimensions.  The star cut of the $120$-cell has $2\,455\,201$ cells in $338$ classes
  \cite{SDR}, and \cite{AKKK26} point to the tiles projected from $E_8$ with symmetry $H_4$ as
  unexplored.  The analogue of Proposition~\ref{prop:forced} and of the search for polytopes whose
  facets are normal to the $60$ axes of the $120$-cell would be the first step.
\end{enumerate}

\paragraph{Programs.}  The ancillary files contain the programs (Python~3, standard library, and one
C++ file), the exact cell catalogue of the star cut they read, and the outputs quoted here: the lists
of dissections are in \texttt{out/*.json}, as triples (class, group element, translation in the six
integer coordinates), and Section~\ref{sec:window} is the output of \texttt{msproj.py}.  The figures
were rendered with Blender from these exact data.

\appendix
\section*{Appendix: vertices of the tiles}
\addcontentsline{toc}{section}{Appendix: vertices of the tiles}

One copy of each tile of Table~\ref{tab:tiles}, in doubled coordinates (all points in $\M$; the unit
dodecahedron is $\{x:e\cdot x\le\tau^3\}$).

\medskip
{\footnotesize\noindent\vertextable}

\end{document}